\documentclass[11pt,a4paper,reqno]{amsart}
\usepackage[T1]{fontenc}
\usepackage{lmodern}
\usepackage[hmargin=26mm,vmargin=26mm,headheight=14pt]{geometry}
\usepackage{amsmath,amssymb,mathtools}
\usepackage[expansion=false]{microtype}
\usepackage[bookmarksnumbered]{hyperref}
\hypersetup{pdftitle={On Greenberg's conjecture for elliptic curves},
  pdfauthor={},pdfborder={0 0 0},citebordercolor={0 1 0}}

\makeatletter
\renewcommand*{\@cite@ofmt}[1]{%
  \hbox{\hypersetup{pdfborder={0 0 1}}\vphantom{[}#1}}
\makeatother

\numberwithin{equation}{section}
\newcommand{\eqnum}[1]{\eqno\hbox{\refstepcounter{equation}\label{#1}\normalfont(\theequation)}}

\newtheorem{thm}{Theorem}[section]
\newtheorem{prop}[thm]{Proposition}
\newtheorem{lem}[thm]{Lemma}
\newtheorem*{conj}{Conjecture}
\newtheorem*{conjA}{Conjecture A}
\newtheorem{cor}[thm]{Corollary}
\theoremstyle{remark}
\newtheorem{remark}[thm]{Remark}

\newcommand{\Q}{\mathbb{Q}}
\newcommand{\Z}{\mathbb{Z}}
\newcommand{\R}{\mathbb{R}}
\newcommand{\T}{\mathbb{T}}
\newcommand{\E}{\mathbb{E}}
\newcommand{\F}{\mathbb{F}}
\newcommand{\cS}{\mathcal{S}}
\newcommand{\cP}{\mathcal{P}}
\newcommand{\cB}{\mathcal{B}}
\DeclareMathOperator{\supp}{supp}
\newcommand{\cA}{\mathcal{A}}
\newcommand{\one}{\mathbf{1}}
\newcommand{\triv}{\one}
\newcommand{\an}{\mathrm{an}}
\newcommand{\eps}{\varepsilon}
\newcommand{\dd}{\,\mathrm{d}}
\DeclareMathOperator{\Sel}{Sel}
\DeclareMathOperator{\Hom}{Hom}
\DeclareMathOperator{\Gal}{Gal}
\DeclareMathOperator{\ord}{ord}
\DeclareMathOperator{\htn}{ht}
\DeclareMathOperator{\lcm}{lcm}
\DeclareMathOperator{\GL}{GL}
\DeclareMathOperator{\Char}{char}
\DeclareFontFamily{U}{wncy}{}
\DeclareFontShape{U}{wncy}{m}{n}{<->wncyr10}{}
\DeclareSymbolFont{cyrillic}{U}{wncy}{m}{n}
\DeclareMathSymbol{\Sha}{\mathord}{cyrillic}{"58}

\begin{document}

\title[]{On Greenberg's conjecture for elliptic curves}
\author[]{Haoyuan Geng \& Shuai Zhai}

\begin{abstract}
Let $E$ be an elliptic curve over $\Q$. For all but finitely many primes $p$, we prove Greenberg's $\mu=0$ conjecture in the ordinary case and its signed analogue in the supersingular case. As a consequence, we prove Conjecture A of Coates--Sujatha for $E$ at all but finitely many primes. We also obtain upper bounds for the Iwasawa $\lambda$-invariants in both cases. Our proof combines two estimates, a sieve bound for the second moment of certain sums of modular symbols and a lower bound for their correlation with short Fourier sums.
\end{abstract}

\maketitle
\raggedbottom
\setlength{\abovedisplayskip}{5.5pt plus 2pt minus 2pt}
\setlength{\belowdisplayskip}{5.5pt plus 2pt minus 2pt}
\setlength{\abovedisplayshortskip}{3pt plus 2pt}
\setlength{\belowdisplayshortskip}{4.5pt plus 2pt minus 1pt}

\section{Introduction}\label{sec:intro}

In 1959, Iwasawa \cite{Iwa59} established his fundamental formula for the growth of the $p$-parts of class numbers in $\Z_p$-extensions. Fix a prime $p$ and normalise $v_p$ by $v_p(p)=1$, with $v_p(0)=+\infty$. Let $F_\infty/F$ be a $\Z_p$-extension of a number field $F$. Denote by $h_n$ the class number of the intermediate field $F_n$ with $[F_n:F]=p^n$. Then, for all sufficiently large $n$, we have
$$
 v_p(h_n)=\lambda n+\mu p^n+\nu,
$$
where $\lambda,\mu,\nu\in\Z$ and $\lambda,\mu\ge0$. At the 1970 ICM in Nice, Iwasawa \cite{Iwa70} conjectured that ${\mu=0}$ for the cyclotomic $\Z_p$-extension of every number field. He later constructed noncyclotomic $\Z_p$-extensions with $\mu>0$ \cite{Iwa73}. In 1979, Ferrero--Washington \cite{FW} settled the ${\mu=0}$ conjecture for abelian extensions of $\Q$. In 1984, Mazur--Wiles \cite{MW} proved the celebrated main conjecture of Iwasawa theory over $\Q$ for every odd prime $p$.

The Iwasawa theory of abelian varieties goes back to Mazur's seminal 1972 paper \cite{MazurControl} on $p$-primary Selmer groups over $\Z_p$-extensions. In 1977, Coates--Wiles \cite{CW} used Iwasawa theory to make the first major breakthrough towards the Birch and Swinnerton-Dyer conjecture.

Mazur's theory also suggests an analogue of Iwasawa's $\mu=0$ conjecture for elliptic curves. To state it, let $E/\Q$ be an elliptic curve of conductor $N$ and let $\Q_\infty/\Q$ be the cyclotomic $\Z_p$-extension. For $\Q\subseteq L\subseteq\Q_\infty$, write $\Sel_E(L)_p$ for the $p$-primary Selmer group of $E$ over $L$ and $E[p^k]$ for the $p^k$-torsion subgroup of $E(\overline{\Q})$. Denote 
$$
 \Gamma=\Gal(\Q_\infty/\Q),\ \ \Lambda=\Z_p[[\Gamma]],\ \ X_E(\Q_\infty)=\Hom\bigl(\Sel_E(\Q_\infty)_p,\Q_p/\Z_p\bigr).
$$
Let $\gamma$ be a topological generator of $\Gamma$ and put $T=\gamma-1$. Then $\Lambda=\Z_p[[T]]$. If $E$ has good ordinary reduction at $p$, then $X_E(\Q_\infty)$ is torsion over $\Lambda$ by the work of Rubin \cite{Rubin} and Kato \cite{Kato}. Writing $\Char_\Lambda$ for the characteristic ideal, we define the Iwasawa invariants $\mu_E$ and $\lambda_E$ by
$$
 \Char_\Lambda X_E(\Q_\infty)=(p^{\mu_E}g_E(T)),\ \ \lambda_E=\deg g_E,
$$
where $g_E(T)\in\Z_p[T]$ is monic and $g_E(T)\equiv T^{\lambda_E}\pmod p$. The vanishing of $\mu_E$ is the subject of the following longstanding conjecture of Greenberg \cite{Gre}.

\begin{conj}[Greenberg]
Let $E$ be an elliptic curve defined over $\Q$ and let $p$ be a prime of good ordinary reduction for $E$. If $E[p]$ is irreducible as a Galois module, then we have
$$
 \mu_E=0.
$$
\end{conj}

In this paper, we fix $E$ and let $p$ vary. By Mazur's remarkable result on rational isogenies \cite{Mazur}, $E[p]$ is irreducible for $p>163$. Our main result is as follows.

\begin{thm}\label{main}
Let $E$ be an elliptic curve defined over $\Q$. Then, for all but finitely many primes $p$ of good ordinary reduction for $E$, we have
$$
 \mu_E=0.
$$
\end{thm}

Let $f_E^{\an}(T)$ denote the cyclotomic $p$-adic $L$-function of $E$ on the trivial branch, normalised by the real N\'eron period $\Omega_E$, and let $\mu_E^{\an},\lambda_E^{\an}$ be its Iwasawa invariants. By the cyclotomic main conjecture \cite{BCS,Rubin}, we have $\mu_E=\mu_E^{\an}$ and $\lambda_E=\lambda_E^{\an}$ for all sufficiently large ordinary primes $p$. We shall prove that $\mu_E^{\an}=0$, that is, $f_E^{\an}\notin p\Lambda$. To deduce Theorem \ref{main} from this vanishing, we need only the inclusion
$$
 (f_E^{\an})\subseteq\Char_\Lambda X_E(\Q_\infty).
$$
This follows from Rubin \cite{Rubin} if $E$ has complex multiplication and from Kato \cite{Kato} otherwise.

Assuming that $E(\Q)$ and the Tate--Shafarevich group $\Sha_E(\Q)$ are finite, Greenberg \cite{Gre} proved that $\Sel_E(\Q_\infty)_p=0$ for all ordinary primes outside a set of density zero. This set is finite if some curve in the isogeny class has nontrivial rational torsion.

For $p\nmid N$, put $a_p=p+1-\#\widetilde E(\F_p)$, where $\widetilde E$ is the reduction of $E$ modulo $p$. If $p$ is ordinary, let $\alpha_p$ be the unit root of $X^2-a_pX+p$. By the interpolation formula \cite{MTT}, we have
$$
 f_E^{\an}(0)=(1-\alpha_p^{-1})^2\frac{L(E,1)}{\Omega_E},
$$
where $L(E,s)$ is the $L$-function of $E/\Q$. Suppose that $L(E,1)\ne0$. For all sufficiently large ordinary primes with $a_p\not\equiv1\pmod p$, the constant term $f_E^{\an}(0)$ is a unit. It follows that $\mu_E=\lambda_E=0$ for such primes. When $L(E,1)=0$, the constant term vanishes and gives no information on $\mu_E$. It is worth pointing out that Theorem \ref{main} applies to curves of arbitrary rank and covers all sufficiently large anomalous primes, that is, those for which $a_p\equiv1\pmod p$.

For certain curves of analytic rank zero, Chakravarthy \cite{ChRank} gave explicit conditions on $p$ under which $\mu_E=\lambda_E=0$. For curves of arbitrary rank, he obtained $\mu_E\le1$ for all but finitely many ordinary primes \cite{Ch}. He uses Chinta's nonvanishing theorem \cite{Chinta} to obtain a nonzero linear combination of modular symbols at two successive levels. After clearing denominators, he uses continued fractions to bound the resulting integer by $O_E(p^{3/2}\log p)$. This bound does not rule out divisibility by $p$. We let the level grow with $p$ and use methods of analytic number theory to compare sums of modular symbols attached to two lifts of the same residue class. From our moment estimates we obtain a nonzero difference of absolute value less than $p$.

For results at a fixed ordinary prime, see Greenberg--Vatsal \cite{GV}, Trifkovi\'c \cite{Trifkovic} and Lin--Yin \cite{LY} when $E[p]$ is reducible, and Ray \cite{Ray} when $E[p]$ is irreducible.

If $p\ge5$ is supersingular, it follows from Hasse's bound that $a_p=0$. Let $\Sel_E^\pm(\Q_\infty)_p$ denote Kobayashi's signed Selmer groups \cite{Kob} and put
$$
 X_E^\pm(\Q_\infty)=
 \Hom\bigl(\Sel_E^\pm(\Q_\infty)_p,\Q_p/\Z_p\bigr).
$$
Write $\mu_E^\pm,\lambda_E^\pm$ for the Iwasawa invariants of $X_E^\pm(\Q_\infty)$ and $\mu_E^{\an,\pm},\lambda_E^{\an,\pm}$ for those of Pollack's signed $p$-adic $L$-functions \cite{Pol}. Here the analytic signs $+$ and $-$ correspond to the algebraic signs $-$ and $+$, respectively. The supersingular analogue of Greenberg's conjecture is due to Perrin-Riou \cite{Per} and Pollack \cite{Pol}. In this case, we prove the following result.

\begin{thm}\label{signed}
Let $E$ be an elliptic curve defined over $\Q$. Then, for all but finitely many primes $p$ of good supersingular reduction for $E$, we have
$$
 \mu_E^+=\mu_E^-=\mu_E^{\an,+}=\mu_E^{\an,-}=0.
$$
\end{thm}

For a fixed sign $s$ and integer $\ell\ge0$, Gajek-Leonard \cite{GL} obtained $\mu_E^{\an,s}\le1$ for all but finitely many supersingular primes with $\lambda_E^{\an,s}=\ell$. He--Yan \cite{HY} also compare two coefficients at the same level. Under their joint cusp surjectivity hypothesis, they prove the analytic vanishing conjectures at ordinary and supersingular primes.

Let $X_E^0(\Q_\infty)$ denote the Pontryagin dual of the fine $p$-primary Selmer group of $E$ over $\Q_\infty$, defined by imposing the zero local condition at every prime above $pN$. In this setting, the conjecture of Coates--Sujatha \cite{CS} takes the following form.

\begin{conjA}[Coates--Sujatha]
Let $E$ be an elliptic curve over $\Q$. For every odd prime $p$, the module $X_E^0(\Q_\infty)$ is finitely generated over $\Z_p$.
\end{conjA}

For $p\nmid 6N$, we obtain from the local conditions that
$$
 \begin{aligned}
 X_E(\Q_\infty)&\twoheadrightarrow X_E^0(\Q_\infty)
   &&\text{if $p$ is ordinary},\\
 X_E^\pm(\Q_\infty)&\twoheadrightarrow X_E^0(\Q_\infty)
   &&\text{if $p$ is supersingular}.
 \end{aligned}
$$
By Theorems \ref{main} and \ref{signed} and the structure theorem, the modules on the left are finitely generated over $\Z_p$ for all sufficiently large $p$. The same holds for $X_E^0(\Q_\infty)$, so its $\mu$-invariant vanishes. We thus obtain the following result.

\begin{thm}\label{fine}
Conjecture A of Coates--Sujatha is true for all but finitely many primes~$p$.
\end{thm}

Our method also yields the following upper bounds for the Iwasawa $\lambda$-invariants. Let $c_{\rm ST}$ be the mean of $|2\cos\theta|$ with respect to the Sato--Tate measure of $E$. Put
$$
 \kappa=2-2c_{\rm ST},\ \ \beta_E=\frac{2}{2+3\kappa}=
 \begin{cases}
 (4-8/\pi)^{-1},&\text{if $E$ has no complex multiplication},\\[2pt]
 (4-6/\pi)^{-1},&\text{if $E$ has complex multiplication}.
 \end{cases}
$$

\begin{thm}\label{lambda}
Let $E$ be an elliptic curve defined over $\Q$, and let $\beta>\beta_E$. For all but finitely many primes $p$ of good ordinary reduction, we have
$$
 \lambda_E<\exp(p^\beta).
$$
For all but finitely many primes $p$ of good supersingular reduction, we have
$$
 \max\{\lambda_E^+,\lambda_E^-,\lambda_E^{\an,+},
                    \lambda_E^{\an,-}\}<\exp(p^\beta).
$$
\end{thm}

The exceptional set may depend on $E$ and $\beta$. For example, we may take $\beta=4/5$ for every $E$.

Let $\Q_n$ be the layer of degree $p^n$ in $\Q_\infty/\Q$ and put $r_n=\operatorname{rank}E(\Q_n)$, $r_\infty=\operatorname{rank}E(\Q_\infty)$. For an abelian group $A$, write $A[p^k]=\ker(p^k:A\to A)$ and $A[p^\infty]=\bigcup_{k\ge1}A[p^k]$. Suppose that $p$ is ordinary and that $\Sha_E(\Q_n)[p^\infty]$ is finite for every $n\ge0$. It follows from Greenberg's analogue of Iwasawa's formula \cite{Gre} that for all sufficiently large $n$, we have 
$$
 v_p\bigl(\#\Sha_E(\Q_n)[p^\infty]\bigr)=\mu_Ep^n+(\lambda_E-r_\infty)n+\nu_E,
$$
where $\nu_E$ is an integer independent of $n$. For fixed $k$, we can describe $\Sha_E(\Q_n)[p^k]$ without the finiteness assumption.

\begin{cor}\label{cor:sha}
Let $E$ be an elliptic curve over $\Q$ and let $\beta>\beta_E$. For all but finitely many primes $p$ of good ordinary reduction for $E$, we have
$$
 r_n+\dim_{\F_p}\Sha_E(\Q_n)[p]\le\lambda_E<\exp(p^\beta)
 \ \ (n\ge0),
$$
where the first inequality becomes an equality for all sufficiently large $n$. For each fixed integer $k\ge1$, we also have
$$
 \Sha_E(\Q_n)[p^k]\simeq(\Z/p^k\Z)^{\lambda_E-r_\infty}
 \ \ (n\gg_{E,p,k}1).
$$
\end{cor}

To prove Theorems \ref{main}, \ref{signed} and \ref{lambda}, we compare two sums of modular symbols at the same level. Let $f$ be the normalised newform attached to $E$. Choose an integer $d_E>0$, depending only on $E$, such that
$$
 S_j(x):=\frac{d_E}{\Omega_E}\sum_{\substack{\eta\bmod p^j\\ \eta^{p-1}\equiv1\pmod{p^j}}}\Re\left(2\pi i\int_{i\infty}^{\eta x/p^j} f(z)\dd z\right)\in\Z\ \ (j\ge1,\ p\nmid x).
$$

For $\beta_E<\beta<1$, put $n=\lfloor p^\beta/\log p\rfloor$. Choose a pair of units $x,x'$ modulo $p^n$ uniformly subject to $x\equiv x'\pmod{p^{n-1}}$ and put $D_n=S_n(x)-S_n(x')$. In the ordinary case, the correction term $\alpha_p^{-1}S_{n-1}(x)$ is the same for both lifts and cancels on subtraction. Thus, for all sufficiently large ordinary primes $p$, we have
$$
 0<|D_n|<p\ \Longrightarrow\ D_n\not\equiv0\pmod p\ \Longrightarrow\ \mu_E=0,\ \ \lambda_E<(p-1)p^{n-2}<\exp(p^\beta).
$$

A sieve as in Holowinsky \cite{Hol} and the Sato--Tate theorem give an upper bound for the second moment of $D_n$ and hence for $\Pr(|D_n|\ge p)$. To bound $\Pr(D_n\ne0)$ from below, we correlate $D_n$ with a short Fourier sum and apply H\"older's inequality together with an estimate for the fourth moment of this sum. Comparing the bounds gives $\Pr(D_n\ne0)>\Pr(|D_n|\ge p)$. For instance, when $\beta=4/5$, the proof of Theorems \ref{main} and \ref{signed} gives
$$
 \Pr(D_n\ne0)\gg p^{-1/10-o(1)},\ \ \Pr(|D_n|\ge p)\ll p^{-1/5+o(1)}.
$$
Thus some pair satisfies $0<|D_n|<p$. At supersingular primes, we use two consecutive levels, one for each sign.

In Section \ref{sec:transfer}, we give criteria for $\mu=0$ and bounds for $\lambda$ at a finite level. In Section \ref{sec:height}, we establish some preliminary analytic and arithmetic estimates. Sections \ref{sec:long}--\ref{sec:four} deal with the second moment, the correlation and the fourth moment, respectively. In Section \ref{sec:diff}, we combine these estimates with the criteria of Section \ref{sec:transfer} to prove Theorems \ref{main}, \ref{signed} and \ref{lambda}. We then deduce Corollary \ref{cor:sha}. Section \ref{sec:characters} treats the nontrivial branches of the $p$-adic $L$-function at ordinary primes.

\bigskip
\section{Modular symbols and criteria at a finite level}\label{sec:transfer}

In this section we compare sums of modular symbols attached to two lifts of the same residue class. We show that if the sums are not congruent modulo $p$, then $\mu=0$, and we obtain an upper bound for $\lambda$. At a supersingular prime, the parity of the level determines the sign.

Put
$$
 \Gamma_0(N)=\left\{\begin{pmatrix}a&b\\c&d\end{pmatrix}\in\mathrm{SL}_2(\Z):N\mid c\right\},\ \ e(z)=e^{2\pi iz}.
$$
Let $f$ be the normalised newform of weight two on $\Gamma_0(N)$ attached to $E$ \cite{BCDT}. For $\Im z>0$, write
$$
 \begin{aligned}
 f(z)&=\sum_{m\ge1}a_me(mz),&
 \lambda_f(m)&=a_m/\sqrt m,\\
 F(z)&=2\pi i\int_{i\infty}^z f(w)\dd w
       =\sum_{m\ge1}b_me(mz),&
 b_m&=a_m/m.
 \end{aligned}
$$
For $r\in\Q$, let $F(r)=\lim_{y\to0^+}F(r+iy)$. Denote by $\Lambda_E$ the period lattice of a N\'eron differential $\omega_E$. Choose $\Omega_E^0,\Omega_E^->0$, so that
$$
 \Lambda_E\cap\R=\Omega_E^0\Z,\ \ \Lambda_E\cap i\R=i\Omega_E^-\Z.
$$
Let $c_\infty\in\{1,2\}$ be the number of connected components of $E(\R)$. The real N\'eron period of $E$ is
$$
 \Omega_E=\int_{E(\R)}|\omega_E|=c_\infty\Omega_E^0.
$$
Let $X_0(N)$ be the modular curve associated to $\Gamma_0(N)$. Choose a modular parametrisation $\phi:X_0(N)\to E$ over $\Q$ sending $\infty$ to the origin of $E$. Since $\phi^*\omega_E=c\,2\pi i f(z)\dd z$ for some $c\in\Q^\times$, the theorem of Manin--Drinfeld \cite{Drinfeld,Manin} allows us to choose the integer $d_E$ in Section \ref{sec:intro} so that $d_E F(r)\in 2c_\infty\Lambda_E$ for every $r\in\Q$. Taking complex conjugates, we obtain
$$
 d_E\Re F(r)\in\Omega_E\Z,\ \ d_E\Im F(r)\in c_\infty\Omega_E^-\Z.
$$
Put
$$
 c_+=\frac{d_E}{\Omega_E},\ \ c_-=\frac{d_E}{i\Omega_E^-}.
$$
We shall use the integral modular symbols
$$
 s^\pm(r)=\Re\bigl(c_\pm F(r)\bigr)\in\Z\ \ (r\in\Q).
 \eqnum{symbols}
$$
We have $s^\pm(-r)=\pm s^\pm(r)$ and $s^+(0)=d_E L(E,1)/\Omega_E$.

Suppose henceforth that $p\nmid 2N$ and put $\Delta_p=\{\eta\in\Z_p^\times:\eta^{p-1}=1\}$. The cyclotomic character induces the isomorphisms
$$
 \Gamma\simeq\Z_p^\times/\Delta_p\simeq1+p\Z_p.
$$
We choose the topological generator $\gamma$ of $\Gamma$ corresponding to $1+p$.

For $j\ge1$, write $H_{p^j}$ for the image of $\Delta_p$ in $(\Z/p^j\Z)^\times$ and identify these two groups by reduction. Let $\widehat{\Delta_p}$ be the group of complex characters of $\Delta_p$, with trivial character $\triv$. For each character $\chi$, write $\epsilon_\chi=\chi(-1)$ and identify $\pm1$ with the signs $\pm$. For $\chi\in\widehat{\Delta_p}$ and $x\in(\Z/p^j\Z)^\times$, put
$$
 S_{\chi,j}(x)=
 \sum_{\eta\in H_{p^j}}\chi(\eta)s^{\epsilon_\chi}\left(\frac{\eta x}{p^j}\right).
 \eqnum{s2:sum}
$$
Since $s^\pm$ have period one, the sum is independent of the choice of integer representatives. Replacing $\eta$ by $\eta u^{-1}$ in \eqref{s2:sum}, we obtain
$$
 S_{\chi,j}(ux)=\chi(u)^{-1}S_{\chi,j}(x)\ \ (u\in H_{p^j}).
 \eqnum{s2:equiv}
$$
For $x\in\Z_p^\times$ we evaluate $S_{\chi,j}(x)$ by reduction modulo $p^j$. In particular, $S_j=S_{\triv,j}$ agrees with the sum in Section \ref{sec:intro} and $S_j(ux)=S_j(x)$ for $u\in\Delta_p$. In $p$-adic formulae, we identify algebraic numbers with their images under a fixed embedding $\iota_p:\overline{\Q}\hookrightarrow\overline{\Q}_p$. In particular, $\iota_p(\chi(\eta))\in\Z_p^\times$ for $\eta\in\Delta_p$.

For $G=\sum_i g_iT^i\in\Lambda\setminus\{0\}$, recall that
$$
 \mu(G)=\min_i v_p(g_i),\ \ \lambda(G)=\min\{i:v_p(g_i)=\mu(G)\}.
$$
We put $\mu(0)=\lambda(0)=+\infty$ and $\omega_m=(1+T)^{p^m}-1$ for $m\ge0$. For $G\in\Lambda$, we have
$$
 \mu(G)=0\ \Longleftrightarrow\ \overline G\ne0,\ \ \lambda(G)=\ord_T\overline G\ \ \text{if }\mu(G)=0,
$$
where the bar on an element of $\Lambda$ denotes reduction modulo $p$ and $\ord_T$ is the order of vanishing at $T=0$, with $\ord_T0=+\infty$.

\begin{lem}\label{shift}
Let $m\ge1$, $U,G\in\Lambda$ and $\overline U\ne0$. Write
$$
 UG\equiv\sum_{i=0}^{p^m-1}C_i(1+T)^i\pmod{\omega_m},\ \ e=\ord_T\overline U.
$$
There exist $i\equiv i'\pmod{p^{m-1}}$ with $C_i\not\equiv C_{i'}\pmod p$ if and only if
$$
 \mu(G)=0,\ \ \lambda(G)<(p-1)p^{m-1}-e.
$$
\end{lem}

\begin{proof}
Since $\overline\omega_m=T^{p^m}$, we may work in $\Lambda/(p,\omega_m)=\F_p[T]/(T^{p^m})$. Multiplication by $\gamma^{p^{m-1}}$ permutes the basis $\{\gamma^i:0\le i<p^m\}$ by $i\mapsto i+p^{m-1}\pmod{p^m}$. The orbits are precisely the residue classes modulo $p^{m-1}$. Hence the required pair exists if and only if
$$
 0\ne(\gamma^{p^{m-1}}-1)\overline U\,\overline G
     =T^{p^{m-1}}\overline U\,\overline G.
$$
This is equivalent to $\overline G\ne0$ and $p^{m-1}+e+\ord_T\overline G<p^m$, as required.
\end{proof}

Let $\Omega_{\rm KK}^+$ denote the real N\'eron period used by Kim--Kurihara \cite[\S 1.2.2]{KK}. Since $(\Q\Lambda_E)\cap\R=\Q\Omega_E$, we obtain from \eqref{symbols} that
$$
 d_{\rm KK}=c_+\Omega_{\rm KK}^+\in\Q^\times,\ \ s^+(x)=d_{\rm KK}\frac{\Re F(x)}{\Omega_{\rm KK}^+}\ \ (x\in\Q).
$$
Write $\zeta_j=e(1/j)$ for $j\ge1$. For $m\ge0$, let $\Theta_m$ be the image in $\Q_p[\Gamma/\Gamma^{p^m}]$ of the Mazur--Tate element of conductor $p^{m+1}$, with $\sigma_a(\zeta_{p^{m+1}})=\zeta_{p^{m+1}}^a$ for $p\nmid a$. Grouping the terms according to the image of $\sigma_a$ in $\Gamma/\Gamma^{p^m}$, we obtain
$$
 2d_{\rm KK}\Theta_m=
 \sum_{i=0}^{p^m-1}S_{m+1}(\gamma^i)(1+T)^i.
 \eqnum{mt}
$$
The factor $2$ arises because the sum defining $\Theta_m$ is taken over $(\Z/p^{m+1}\Z)^\times/\{\pm1\}$. Since $S_{m+1}(\gamma^i)\in\Z$, it follows from \eqref{mt} that $\Theta_m\in\Z_p[\Gamma/\Gamma^{p^m}]=\Lambda/(\omega_m)$ whenever $2d_{\rm KK}\in\Z_p^\times$.

\subsection{Ordinary primes}
Suppose that $p\nmid a_p$ and put $v=\alpha_p^{-1}$, where $\alpha_p$ is the unit root of $X^2-a_pX+p$. Then $va_p=1+pv^2$. Following Mazur--Tate--Teitelbaum \cite{MTT}, we put
$$
 \nu^\pm(a+p^j\Z_p)=v^j\left(s^\pm(a/p^j)-v s^\pm(a/p^{j-1})\right)\ \ (j\ge1,\ p\nmid a).
 \eqnum{dist}
$$

\begin{lem}\label{interpolation}
The distributions $\nu^\pm$ are $\Z_p$-valued measures on $\Z_p^\times$, and $\nu^+(\Z_p^\times)=(1-v)^2s^+(0)$. For a primitive character $\rho$ of conductor $p^j>1$, write $L(E,\rho,s)$ for the twist of $L(E,s)$ by $\rho$. Put $\epsilon_\rho=\rho(-1)$ and write
$$
 \tau(\rho)=\sum_{a\bmod p^j}\rho(a)e\left(\frac{a}{p^j}\right),\ \
 A(\rho)=\sum_{a\bmod p^j}\rho(a)s^{\epsilon_\rho}\left(\frac{a}{p^j}\right).
$$
Then we have
$$
 \begin{gathered}
 A(\rho)=c_{\epsilon_\rho}\tau(\rho)L(E,\rho^{-1},1),\\
 \int_{\Z_p^\times}\iota_p(\rho)\dd\nu^{\epsilon_\rho}=v^j\iota_p\bigl(A(\rho)\bigr).
 \end{gathered}
$$
\end{lem}

\begin{proof}
For $0<R<1$, put $F_j(a;R)=\sum_{m\ge1}b_mR^me(ma/p^j)$. The Hecke relation $pb_{ph}=a_pb_h-b_{h/p}$, with $b_x=0$ for $x\notin\Z$, gives
$$
 \sum_{t=0}^{p-1}F_{j+1}(a+tp^j;R)
 =p\sum_{h\ge1}b_{ph}R^{ph}e(ha/p^j)
 =a_pF_j(a;R^p)-F_{j-1}(a;R^{p^2}).
$$
Letting $R\to1^-$ and using \eqref{symbols}, we obtain
$$
 \sum_{t=0}^{p-1}s^\pm\left(\frac{a+tp^j}{p^{j+1}}\right)
 =a_ps^\pm(a/p^j)-s^\pm(a/p^{j-1}).
 \eqnum{hecke}
$$
Since $va_p-pv^2=1$, it follows from \eqref{dist} and \eqref{hecke} that
$$
 \begin{aligned}
 \sum_{t=0}^{p-1}\nu^\pm(a+tp^j+p^{j+1}\Z_p)
 &=v^j\bigl((va_p-pv^2)s^\pm(a/p^j)-v s^\pm(a/p^{j-1})\bigr)\\
 &=\nu^\pm(a+p^j\Z_p).
 \end{aligned}
$$
Thus $\nu^\pm$ are measures with values in $\Z_p$. Summing $F_1(a;R)$ over $a\bmod p$, subtracting $F_1(0;R)$ and letting $R\to1^-$, we find that $\sum_{a=1}^{p-1}s^+(a/p)=(a_p-2)s^+(0)$. Hence
$$
 \nu^+(\Z_p^\times)=\bigl(v(a_p-2)-(p-1)v^2\bigr)s^+(0)=(1-v)^2s^+(0).
$$
Pairing $a$ and $-a$ and evaluating the Gauss sum, we have
$$
 A(\rho)=c_{\epsilon_\rho}\lim_{R\to1^-}\sum_{a\bmod p^j}\rho(a)F_j(a;R)
 =c_{\epsilon_\rho}\tau(\rho)\lim_{R\to1^-}\sum_{m\ge1}b_m\overline\rho(m)R^m.
$$
By the Mellin integral representation of the twisted $L$-function, the last limit equals $L(E,\rho^{-1},1)$. This proves the formula for $A(\rho)$ (see also Zhai \cite{Zhai,ZhaiPAMQ} for quadratic characters). Since $\rho$ is primitive, we have
$$
 \sum_{t=0}^{p-1}\rho(b+tp^{j-1})=0.
$$
Consequently the term involving $s^{\epsilon_\rho}(a/p^{j-1})$ in \eqref{dist} contributes zero to the integral, which is therefore $v^j\iota_p(A(\rho))$.
\end{proof}

For $j\ge2$, $\chi\in\widehat{\Delta_p}$ and $i\in\Z$, put
$$
 \begin{aligned}
 A_{\chi,j}(i)&=\sum_{\eta\in H_{p^j}}\chi(\eta)\nu^{\epsilon_\chi}(\eta\gamma^i+p^j\Z_p)\\
 &=v^j\bigl(S_{\chi,j}(\gamma^i)-vS_{\chi,j-1}(\gamma^i)\bigr),\\
 B_{\chi,j}(T)&=\sum_{i=0}^{p^{j-1}-1}A_{\chi,j}(i)(1+T)^i.
 \end{aligned}
 \eqnum{s2:coeff}
$$
The formula for $A_{\chi,j}(i)$ in terms of the two sums follows from \eqref{s2:sum} and \eqref{dist}. Since $v_p(\gamma^a-1)=1+v_p(a)$ for $a>0$, the powers $\gamma^{i+tp^{j-1}}$, $0\le t<p$, represent the $p$ lifts of $\gamma^i\bmod p^j$ to level $j+1$. By Lemma \ref{interpolation} and \eqref{s2:coeff}, we obtain
$$
 \sum_{t=0}^{p-1} A_{\chi,j+1}(i+tp^{j-1})=A_{\chi,j}(i),\ \ B_{\chi,j+1}\equiv B_{\chi,j}\pmod{\omega_{j-1}}.
$$
Since $\omega_m\in(p,T)^{m+1}$ and the ideals $(\omega_m)$ are closed, the sequence $(B_{\chi,j})_{j\ge2}$ converges in $\Lambda$. Its limit $\mathcal L_\chi$ is uniquely determined by
$$
 \mathcal L_\chi\equiv B_{\chi,j}\pmod{\omega_{j-1}}\ \ (j\ge2).
 \eqnum{series}
$$
Write $[T^a]G$ for the coefficient of $T^a$ in $G$. If $a\ge0$, $b\ge1$ and $j-1\ge b+v_p(a!)$, then $a!\binom{X}{a}\in\Z[X]$ gives $\binom{i+p^{j-1}}a\equiv\binom ia\pmod{p^b}$. Comparing coefficients in \eqref{series}, we find that
$$
 [T^a]\mathcal L_\chi\equiv\sum_{i=0}^{p^{j-1}-1}
 A_{\chi,j}(i)\binom{i}{a}\pmod{p^b}.
$$

\begin{prop}\label{finite}
Let $n\ge2$. There exist integers $x,x'$ prime to $p$ such that
$$
 x\equiv x'\pmod{p^{n-1}},\ \ S_{\chi,n}(x)\not\equiv S_{\chi,n}(x')\pmod p
$$
if and only if
$$
 \mu(\mathcal L_\chi)=0,\ \ \lambda(\mathcal L_\chi)<(p-1)p^{n-2}.
 \eqnum{test}
$$
\end{prop}

\begin{proof}
For $p\nmid xx'$, we have $x\equiv x'\pmod{p^{n-1}}$ if and only if
$$
 x\equiv h\gamma^i,\ \ x'\equiv h\gamma^{i'}\pmod{p^n},\ \ h\in H_{p^n},\ \ i\equiv i'\pmod{p^{n-2}}
$$
for some $h,i,i'$. As $\gamma^i\equiv\gamma^{i'}\pmod{p^{n-1}}$, the two terms involving $S_{\chi,n-1}$ in \eqref{s2:coeff} cancel on subtraction. We obtain from \eqref{s2:equiv} that
$$
 A_{\chi,n}(i)-A_{\chi,n}(i')
 =v^n\chi(h)\bigl(S_{\chi,n}(x)-S_{\chi,n}(x')\bigr).
 \eqnum{cancel}
$$
Since $v^n\chi(h)\in\Z_p^\times$, it follows from \eqref{cancel} that
$$
 S_{\chi,n}(x)\not\equiv S_{\chi,n}(x')\pmod p
 \ \Longleftrightarrow\ A_{\chi,n}(i)\not\equiv A_{\chi,n}(i')\pmod p.
$$
Applying Lemma \ref{shift} to \eqref{series} with $(m,U,G)=(n-1,1,\mathcal L_\chi)$, we see that such a pair $i,i'$ exists if and only if \eqref{test} holds.
\end{proof}

For $G\in\Lambda[1/p]$, put $G^\iota(T)=G((1+T)^{-1}-1)$. Let $\rho$ be a character of $\Gamma$ of conductor $p^j>1$ and put $\zeta=\iota_p(\rho(\gamma))$. By \eqref{series}, Lemma \ref{interpolation} and the interpolation formula of Greenberg--Vatsal \cite{GV}, we have
$$
 \mathcal L_\triv^\iota(\zeta-1)
 =\int_{\Z_p^\times}\iota_p(\rho^{-1})\dd\nu^+
 =d_E v^j\iota_p\left(\frac{\tau(\rho^{-1})L(E,\rho,1)}{\Omega_E}\right)
 =d_E f_E^{\an}(\zeta-1).
$$
Since this equality holds for infinitely many distinct $\zeta$, the Weierstrass preparation theorem gives $\mathcal L_\triv^\iota=d_E f_E^{\an}$. Let $g_N$ be the image of $-N^{-1}$ in $\Gamma$ and $\epsilon_N$ the Fricke eigenvalue of $f$. By the Fricke relation \eqref{fricke} in Lemma \ref{lem:fricke}, we have $S_j(g_Nx^{-1})=-\epsilon_N S_j(x)$. Applying this identity at levels $j$ and $j-1$ in \eqref{s2:coeff} and replacing $x=\gamma^i$ by $g_Nx^{-1}$ in the sum for $B_{\triv,j}^\iota$, we obtain
$$
 B_{\triv,j}^\iota\equiv-\epsilon_N g_N^{-1}B_{\triv,j}\pmod{\omega_{j-1}}.
$$
Letting $j\to\infty$ in this congruence and using \eqref{series}, we obtain $d_E f_E^{\an}=-\epsilon_N g_N^{-1}\mathcal L_\triv$. Hence, for $p\nmid d_E$, we have
$$
 (\mathcal L_\triv)=(f_E^{\an})\ \text{in }\Lambda.
 \eqnum{periods}
$$

Write $f_E=p^{\mu_E}g_E(T)$ for the generator of $\Char_\Lambda X_E(\Q_\infty)$ chosen in Section \ref{sec:intro}.

\begin{prop}\label{algebra}
For all but finitely many good ordinary primes $p$, we have
$$
 (f_E^{\an})=\Char_\Lambda X_E(\Q_\infty)=(f_E).
 \eqnum{div}
$$
\end{prop}

\begin{proof}
If $E$ has complex multiplication (CM), fix a $\Q$-isogeny $\phi_0:E\to E'$ such that $E'$ has CM by the maximal order (see Pollack--Rubin \cite[\S 1]{PR}). For $p\nmid\deg\phi_0$, the isogeny identifies the $p$-primary Selmer groups and $\Omega_E/\Omega_{E'}\in\Z_p^\times$. Since $E$ and $E'$ have the same $L$-function, Rubin's theorem \cite[Theorem 12.3]{Rubin} for $E'$ gives \eqref{div}.

Suppose now that $E$ has no CM. By Serre \cite{Serre}, the Galois image on the Tate module $T_pE=\varprojlim_k E[p^k]$ is $\GL_2(\Z_p)$ for all sufficiently large $p$. Thus $E[p]$ is irreducible. Let $\mu_{p^\infty}$ be the group of roots of unity of $p$-power order. By the Weil pairing, we may choose $\sigma\in\Gal(\overline{\Q}/\Q(\mu_{p^\infty}))$ such that
$$
 \sigma|_{T_pE}=\begin{pmatrix}1&1\\0&1\end{pmatrix},\ \ T_pE/(\sigma-1)T_pE\simeq\Z_p.
$$
Now \eqref{div} follows from Burungale--Castella--Skinner \cite[Theorem 1.1.2(b)]{BCS}.
\end{proof}

\begin{remark}
For Theorem \ref{main}, it suffices to use $(f_E^{\an})\subseteq(f_E)$, since
$$
 f_E^{\an}=f_Eh,\ \ h\in\Lambda,\ \ \mu_E^{\an}=0
 \ \Longrightarrow\ \mu_E=0,\ \ \lambda_E\le\lambda_E^{\an}.
$$
If $E$ has no complex multiplication, this inclusion follows from Kato \cite[Theorem 17.4(3)]{Kato} for all sufficiently large ordinary primes. Skinner--Urban \cite{SU} proved the reverse inclusion under further ramification hypotheses.
\end{remark}

\subsection{Supersingular primes}\label{sec:signed}
Suppose that $p\ge5$ is supersingular, so that $a_p=0$. For $s\in\{+,-\}$, write $L_p^s(T)$ for Pollack's signed $p$-adic $L$-function. For $s\in\{+,-\}$, let $-s$ denote the opposite sign. With the sign convention of \cite[Remark 3.1]{KK}, $L_p^s(T)$ corresponds to $X_E^{-s}(\Q_\infty)$.

Let $\Phi_j$ denote the $j$th cyclotomic polynomial. For $m\ge1$, put
$$
 s_m=\begin{cases}
 +,&m\text{ odd},\\
 -,&m\text{ even},
 \end{cases}
 \ \ P_m(T)=\prod_{\substack{1\le j<m\\j\not\equiv m\bmod 2}}
 \Phi_{p^j}(1+T),\ \ q_m=\deg P_m.
$$
If $2d_{\rm KK}\in\Z_p^\times$, Pollack's congruence \cite[Proposition 6.18]{Pol} (see also \cite[Proposition 1.11]{KK}) gives
$$
 \Theta_m\equiv u_m P_m(T)L_p^{s_m}(T)\pmod{\omega_m}
 \eqnum{signedcong}
$$
for some $u_m\in\Lambda^\times$.

\begin{prop}\label{signedtest}
Suppose that $2d_{\rm KK}\in\Z_p^\times$. If there exist integers $x,x'$ prime to $p$ with
$$
 x\equiv x'\pmod{p^m},\ \ S_{m+1}(x)\not\equiv S_{m+1}(x')\pmod p,
$$
then we have
$$
 \mu_E^{\an,s_m}=0,\ \ \lambda_E^{\an,s_m}<(p-1)p^{m-1}-q_m.
$$
\end{prop}

\begin{proof}
Write $x\equiv h\gamma^i$ and $x'\equiv h\gamma^{i'}\pmod{p^{m+1}}$, with $h\in H_{p^{m+1}}$ and $i\equiv i'\pmod{p^{m-1}}$. By \eqref{s2:equiv}, we have $S_{m+1}(\gamma^i)\not\equiv S_{m+1}(\gamma^{i'})\pmod p$. Combining \eqref{mt} and \eqref{signedcong}, we obtain
$$
 U L_p^{s_m}\equiv\sum_{a=0}^{p^m-1}S_{m+1}(\gamma^a)(1+T)^a\pmod{\omega_m},\ \ U=2d_{\rm KK}u_mP_m.
$$
Since $\Phi_{p^j}(1+T)\equiv T^{p^j-p^{j-1}}\pmod p$, we have
$$
 \overline P_m=T^{q_m},\ \ q_m=\sum_{\substack{1\le j<m\\j\not\equiv m\bmod 2}}(p^j-p^{j-1}).
$$
Thus $\ord_T\overline U=q_m$. Applying Lemma \ref{shift} with $G=L_p^{s_m}$, we obtain the assertion.
\end{proof}

\bigskip
\section{Some analytic and arithmetic estimates}\label{sec:height}

We first estimate the sums of $|b_{ak}b_{bk}|$ needed in Section \ref{sec:long}. We then show that a bounded number of valuations determine, up to sign, the rational numbers of small height representing Teichm\"uller units. In Lemma \ref{line} we count the Teichm\"uller units satisfying a linear congruence with small coefficients. We shall use this lemma in Section \ref{sec:four} to estimate the fourth moment of a short Fourier sum.

Let $d_j(m)$ be the number of ordered factorisations of $m$ into $j$ positive integers. We shall use the estimates
$$
 |\lambda_f(m)|\le d_2(m),\ \ \sum_{m\le X}|\lambda_f(m)|^2\sim c_f X,\ \ \sum_{m\le X}d_2(m)^4\ll X\log^{15}(2X),
 \eqnum{rs}
$$
where $c_f>0$ is a constant. The second estimate in \eqref{rs} follows from Rankin--Selberg theory \cite{IK}. To prove the first, let $\ell\nmid N$ be a prime and put $u_{-1}=0$ and $u_j=a_{\ell^j}$ for $j\ge0$. By the recurrence $u_{j+1}=a_\ell u_j-\ell u_{j-1}$ and Hasse's bound $|a_\ell|\le2\sqrt\ell$, we obtain by induction that
$$
 \begin{gathered}
 \Bigl(u_j-\tfrac{a_\ell}{2}u_{j-1}\Bigr)^2+\Bigl(\ell-\tfrac{a_\ell^2}{4}\Bigr)u_{j-1}^2=\ell^j,\\[2pt]
 |u_j|\le\ell^{j/2}+\sqrt\ell\,|u_{j-1}|\le(j+1)\ell^{j/2}.
 \end{gathered}
$$
For $\ell\mid N$, we have $a_{\ell^j}=a_\ell^j$ and $|a_\ell|\le1$. Thus $|\lambda_f(\ell^j)|\le j+1$ for every prime $\ell$, whence $|\lambda_f(m)|\le d_2(m)$ by multiplicativity. For the last estimate in \eqref{rs}, induction on $j$ gives
$$
 (j+2)^4\le(j+16)(j+1)^3
 \ \ \Longrightarrow\ \ d_2(\ell^j)^4=(j+1)^4\le\binom{j+15}{15}=d_{16}(\ell^j).
$$
It follows by multiplicativity that
$$
 \sum_{m\le X}d_2(m)^4\le\sum_{m\le X}d_{16}(m)
 \le X\left(\sum_{n\le X}\frac1n\right)^{15}\ll X\log^{15}(2X).
$$

By M\"obius inversion of the Hecke relations, we obtain
$$
 \lambda_f(ak)=\sum_{\substack{t\mid(a,k)\\(t,N)=1}}
       \mu(t)\lambda_f(a/t)\lambda_f(k/t),
$$
where $\mu$ is the M\"obius function. Hence, by the triangle inequality and the first two estimates in \eqref{rs},
$$
 \left(\sum_{k\le X}|\lambda_f(ak)|^2\right)^{1/2}
 \le\sum_{t\mid a}d_2(a/t)
        \left(\sum_{j\le X/t}|\lambda_f(j)|^2\right)^{1/2}
 \ll X^{1/2}d_2(a)^2.
$$
For $a,b\in\Z_{>0}$ and $V\ge1$, Cauchy's inequality and $d_2(m)^2\ll m^{0.05}$ now give
$$
 \sum_{V\le k<2V}|b_{ak}b_{bk}|
 =\frac1{\sqrt{ab}}\sum_{V\le k<2V}
       \frac{|\lambda_f(ak)\lambda_f(bk)|}{k}
 \ll\frac{d_2(a)^2d_2(b)^2}{\sqrt{ab}}
 \ll\max(a,b)^{-0.45}.
 \eqnum{slope}
$$

For primes $\ell\nmid N$, write $\lambda_f(\ell)=2\cos\theta_\ell$ with $0\le\theta_\ell\le\pi$. By the Sato--Tate theorem \cite[\S\S 2.4--2.5]{ST} and partial summation, we obtain
$$
 \sum_{\substack{\ell\le z\\\ell\ {\rm prime}}}
       \frac{|\lambda_f(\ell)|}{\ell}
       =(c_{\rm ST}+o(1))\log\log z.
 \eqnum{st}
$$
Here $c_{\rm ST}$ is the mean of $|2\cos\theta|$ with respect to the Sato--Tate measure. Thus
$$
 c_{\rm ST}=\begin{cases}
 \displaystyle\frac4\pi\int_0^\pi|\cos\theta|\sin^2\theta\dd\theta
      =\frac8{3\pi},&\text{if } E\text{ has no CM},\\[6pt]
 \displaystyle\frac1\pi\int_0^\pi|\cos\theta|\dd\theta
      =\frac2\pi,&\text{if } E\text{ has CM}.
 \end{cases}
$$
In the CM case, the point mass of weight $1/2$ at $\theta=\pi/2$ makes no contribution.

In Sections \ref{sec:height}--\ref{sec:diff}, we use the following notation. Fix $0<\alpha<\beta<1$ and put
$$
 n_0=\left\lfloor\frac{p^\beta}{\log p}\right\rfloor,\ \ n\in\{n_0,n_0-1\},\ \ q=p^n,\ \ L=\log q\sim p^\beta.
 \eqnum{param}
$$
For the short Fourier sum in Section \ref{sec:detect}, put
$$
 Y=p^\alpha,\ \ t=\lfloor Y\rfloor,\ \ M=2^{12t},\ \ L_M=\log M\asymp p^\alpha=o(L).
$$
The implied constants may depend on $E,\alpha,\beta$ and the fixed smooth functions. As usual, $p^{o(1)}\ll_\eps p^\eps$ for every fixed $\eps>0$.

Let $R$ be the least integer greater than $3/(\beta-\alpha)$. Let $Q$ be a power of $p$ with $\log Q\gg L$. Recall that $H_Q$ denotes the image of $\Delta_p$ modulo $Q$. In congruences modulo $Q$, denominators are prime to $p$. For each prime $\ell$, normalise $v_\ell$ by $v_\ell(\ell)=1$. For $x=a/b\in\Q^\times$ in lowest terms with $b>0$, put
$$
 \htn(x)=\max(|a|,|b|),\ \ \mathbf v(x)=\bigl(v_\ell(x)\log\ell\bigr)_{\ell\ {\rm prime}}.
$$
Write $\|\cdot\|_1$ for the sum of the absolute values of the coordinates. Since $(a,b)=1$, we have
$$
 \log\htn(x)\le\|\mathbf v(x)\|_1
 =\sum_\ell |v_\ell(x)|\log\ell=\log|ab|\le2\log\htn(x).
$$
For $X\ge1$, put
$$
 \mathcal R_Q(X)=
 \{x\in\Q^\times:v_p(x)=0,\ \ \htn(x)\le X,\ \ x\bmod Q\in H_Q\}.
$$

To bound the rank of the group generated by $\mathcal R_Q(X)$, we use a counting argument similar to that of Bourgain--Konyagin--Shparlinski~\cite{BKS} for prime moduli.

\begin{lem}\label{rank}
Let $m,r\ge1$ be integers and $d\in\{1,2\}$. For $x_i\in\Q^\times$ with $v_p(x_i)=0$, $\htn(x_i)\le X$ and $x_i^d\bmod Q\in H_Q$, we have
$$
 m^r>p-1,\ \ X^{2dmr}<Q
 \ \ \Longrightarrow\ \ \dim_{\R}\langle\mathbf v(x_1),\ldots,\mathbf v(x_r)\rangle<r.
 \eqnum{sq:height}
$$
For fixed $C>0$ and sufficiently large $p$, the group generated by $\mathcal R_Q(M^C)$ modulo signs has rank $<R$. Valuations at fewer than $R$ primes $\ell\le M^C$, $\ell\ne p$, determine each element up to sign. For $\mathcal R_Q(p^C)$, we may take $\ell\le p^C$, and
$$
 \#\mathcal R_Q(p^C)\ll_C(1+\log p)^R.
$$
\end{lem}

\begin{proof}
Write $|x_i|=a_i/b_i$ with $1\le a_i,b_i\le X$ and $p\nmid a_ib_i$. Since $-1\in H_Q$, we have $|x_i|^d\bmod Q\in H_Q$. As $m^r>|H_Q|=p-1$, the pigeonhole principle gives
$$
 \prod_{i=1}^r|x_i|^{de_i}\equiv\prod_{i=1}^r|x_i|^{de'_i}\pmod Q
$$
for some distinct $\mathbf e,\mathbf e'\in\{0,\ldots,m-1\}^r$. On clearing denominators, we obtain
$$
 \prod_{i=1}^r\bigl(a_i^{de_i}b_i^{de'_i}\bigr)
 \equiv\prod_{i=1}^r\bigl(a_i^{de'_i}b_i^{de_i}\bigr)\pmod Q.
$$
Both integers lie in $[1,X^{2dmr}]$ and $X^{2dmr}<Q$, so they are equal. Taking valuations gives $\sum_i(e_i-e'_i)\mathbf v(x_i)=0$, proving \eqref{sq:height}.

Now take $d=1$ and $r=R$ in \eqref{sq:height}. Put $\xi=(\beta-\alpha)/3$ and $m=1+\lfloor p^\xi\rfloor$. Then
$$
 m^R>p-1,\ \ 2CmR\log M\ll_{C,R}p^{\alpha+\xi}=o(\log Q).
$$
For $X=M^C$ or $p^C$, it follows from \eqref{sq:height} that
$$
 \operatorname{rank}\bigl(v_\ell(x)\bigr)_{\ell\ {\rm prime},\,x\in\mathcal R_Q(X)}<R.
$$
By unique factorisation, the rank of this matrix is the rank of the group generated by $\mathcal R_Q(X)$ modulo signs. Choose a maximal linearly independent set of rows. The corresponding primes $\ell\le X$, $\ell\ne p$, give the required valuations. For $X=p^C$, we have
$$
 |v_\ell(x)|\le\frac{\log X}{\log2},\ \ \#\mathcal R_Q(X)\le2\left(1+\frac{2\log X}{\log2}\right)^R.\eqno\hbox{\qedhere}
$$
\end{proof}

\begin{lem}\label{pack:height}
For integers $r,b\ge0$, put
$$
 \mathcal P_0(b)=0,\ \ \mathcal P_{r+1}(b)=(4b+1)\mathcal P_r(4b)+1.
$$
Let $\mathcal V$ be a finite set of real vectors with $\|v\|_1\le b\rho$ and $\|v-w\|_1>\rho$ for $v\ne w$, where $\rho>0$. If $\#\mathcal V>\mathcal P_r(b)$, then $\mathcal V$ contains $r$ linearly independent vectors.
\end{lem}

\begin{proof}
The case $r=0$ is clear. Suppose the assertion holds for $r$ and $\#\mathcal V>\mathcal P_{r+1}(b)$. Then $b>0$. Choose $j$ and $u\in\mathcal V$ with $|u_j|=\max_{v\in\mathcal V}|v_j|>0$. Put
$$
 t_v=v_j/u_j\in[-1,1],\ \ v'=v-t_vu.
$$
For some integer $a\in[0,4b]$, more than $\mathcal P_r(4b)$ vectors $v$ satisfy $\lfloor2b(1+t_v)\rfloor=a$. For any two such vectors $v\ne w$, we have $|t_v-t_w|\le1/(2b)$ and hence
$$
 \|v'\|_1\le2b\rho,\ \ \|v'-w'\|_1\ge\|v-w\|_1-|t_v-t_w|\,\|u\|_1>\rho/2.
$$
Applying the induction hypothesis with $4b$ and $\rho/2$ in place of $b$ and $\rho$, we obtain $r$ linearly independent vectors $v'$. Since $v'_j=0$ and $u_j\ne0$, the corresponding vectors $v$, together with $u$, are linearly independent.
\end{proof}

To count solutions of a linear congruence, we first lift polynomial relations to a number field. Write $\|P\|_s$ for the $\ell^s$-norm of the coefficients of $P$, $\mathfrak M$ for the Mahler measure and $h_{\rm W}$ for the absolute logarithmic Weil height \cite{BG}.

\begin{lem}\label{height:lift}
Fix $k\ge1$, $C>0$ and $0<\nu<\beta$. Suppose $z_0\in\Z$ and $0\ne P\in\Z[X]$ satisfy
$$
 P(z_0)\equiv0\pmod Q,\ \ \deg P\le k,\ \ \|P\|_1\le2(2p^{2C})^k.
$$
For sufficiently large $p$, there exist $j\le v_p(Q)$ with $j\log p\gg_k L$ and an algebraic number $\theta$ of degree at most $k$ and height $h_{\rm W}(\theta)\ll_{C,k}\log p$ such that
$$
 p^j\mid B_0(z_0)\ \ \Longleftrightarrow\ \ B_0(\theta)=0
 \eqnum{resultant}
$$
for $B_0\in\Z[X]$ with $\deg B_0\ll p^\nu$ and $\log(1+\|B_0\|_\infty)\ll_{C,k,\nu}p^\nu\log p$, with fixed implied constants.
\end{lem}

\begin{proof}
Write $P=c\prod_{i=1}^s A_i$, where $c$ is the content up to sign and the $A_i$ are primitive and irreducible, counted with multiplicity. Since $v_p(c)=O_{C,k}(1)$ and $P(z_0)\equiv0\pmod Q$, we have $1\le s\le k$ for large $p$. We may therefore choose a factor $A=A_i$ with
$$
 j=\min\{v_p(A(z_0)),v_p(Q)\}\ge\frac{v_p(Q)-v_p(c)}{k},\ \ j\log p\gg_k L.
$$
Let $\theta$ be a root of $A$. By the multiplicativity of the Mahler measure and Jensen's inequality, we have
$$
 \begin{aligned}
 \|A\|_\infty&\le2^k\mathfrak M(A)
 \le2^k\mathfrak M(P)\le2^k\|P\|_2\ll_{C,k}p^{2Ck},\\
 \left[\Q(\theta):\Q\right]h_{\rm W}(\theta)&=\log\mathfrak M(A)\le\log\|P\|_2.
 \end{aligned}
$$
Suppose that $B_0\ne0$ and $p^j\mid B_0(z_0)$. Since $p^j\mid A(z_0)$ and $p^\nu\log p=o(L)$, the B\'ezout identity for the resultant and Hadamard's inequality give
$$
 \begin{aligned}
 p^j&\mid\operatorname{Res}(A,B_0),\\
 |\operatorname{Res}(A,B_0)|
 &\le\|A\|_2^{\deg B_0}\|B_0\|_2^{\deg A}
 \le\exp\bigl(O_{C,k,\nu}(p^\nu\log p)\bigr)<p^j.
 \end{aligned}
$$
Thus $\operatorname{Res}(A,B_0)=0$. As $A$ is irreducible, we have $A\mid B_0$ and hence $B_0(\theta)=0$. Conversely, if $B_0(\theta)=0$, then $A\mid B_0$ in $\Z[X]$ by Gauss's lemma. In particular, $p^j\mid B_0(z_0)$, as asserted in \eqref{resultant}.
\end{proof}

\begin{lem}\label{line}
Fix $C>0$. Uniformly for $z\in H_Q$, at most $p^{o(1)}$ elements $h\in H_Q$ satisfy a congruence of the form
$$
 ch\equiv a+bz\pmod Q,\ \ a,b,c\in\Z,\ \ |a|,|b|\le p^C,\ \ 0<|c|\le p^C.
$$
\end{lem}

\begin{proof}
For each such $h$, choose a triple $(a,b,c)$ as above. Since $v_p(c)\le C$, we have $(a,b)\ne(0,0)$. For two triples $(a,b,c)$ and $(a',b',c')$ corresponding to $h,h'$ with $[a:b]=[a':b']$ in $\mathbf P^1(\Q)$, take $(u,u')=(a,a')$ if $a\ne0$ and $(u,u')=(b,b')$ otherwise. Then
$$
 u'ch\equiv uc'h'\pmod Q,\ \ v_p(u'c)=v_p(uc')\le2C.
$$
Put $Q'=Q/p^{\lceil2C\rceil}$ and $\tau=v_p(u'c)$. Cancelling $p^\tau$, we obtain
$$
 h/h'\equiv\frac{uc'/p^\tau}{u'c/p^\tau}\pmod{Q'},\ \ \frac{uc'/p^\tau}{u'c/p^\tau}\in\mathcal R_{Q'}(p^{2C}).
$$
Fixing $h'$ and using the injectivity of $H_Q\to H_{Q'}$, we deduce from Lemma \ref{rank} that there are $O_C((1+\log p)^R)$ units corresponding to each direction $[a:b]$.

Choose one unit $h_i$ for each of the $s$ distinct directions and let $(a_i,b_i,c_i)$ be its triple. Fix $\delta>0$, choose an integer $k\ge2$ with $k\delta/2>1$ and put $m=1+\lfloor p^{\delta/2}\rfloor$. If $s<km$, then $s\le p^\delta$ for large $p$. Suppose now that $s\ge km$ and choose disjoint sets $I_1,\ldots,I_k$ of $m$ indices each. Since $m^k>|H_Q|$, we have
$$
 \prod_{j=1}^k h_{f(j)}=\prod_{j=1}^k h_{g(j)}\ \ \text{in }H_Q
$$
for some distinct tuples $(f(1),\ldots,f(k))$ and $(g(1),\ldots,g(k))$ in $I_1\times\cdots\times I_k$. Put $L_i(U,V)=a_iU+b_iV$ and
$$
 P_*(U,V)=
 \prod_{j=1}^k\bigl(c_{g(j)}L_{f(j)}(U,V)\bigr)
 -\prod_{j=1}^k\bigl(c_{f(j)}L_{g(j)}(U,V)\bigr).
$$
Choose $i\in\{f(1),\ldots,f(k)\}\setminus\{g(1),\ldots,g(k)\}$. Since $L_i(b_i,-a_i)=0$ and $L_{g(j)}(b_i,-a_i)\ne0$ for all $j$, we have $P_*(b_i,-a_i)\ne0$. By homogeneity, $P(X)=P_*(1,X)$ is nonzero. For any lift $z_0$ of $z$, the congruences $L_i(1,z_0)\equiv c_i h_i\pmod Q$ and the equality of the two products in $H_Q$ give
$$
 P(z_0)\equiv0\pmod Q,\ \ \deg P\le k,\ \ \|P\|_1\le2(2p^{2C})^k.
$$

Let $j,\theta$ be as in Lemma \ref{height:lift} for $P$ and $\nu=\beta/3$. Put $K=\Q(\theta)$ and $\xi_i=L_i(1,\theta)/c_i$. Applying \eqref{resultant} to $L_i(1,X)$ and $c_{i'}L_i(1,X)-c_iL_{i'}(1,X)$, respectively, we obtain
$$
 \begin{aligned}
 \xi_i=0&\ \Longrightarrow\ p^j\mid c_i h_i,\\
 \xi_i=\xi_{i'}&\ \Longrightarrow\ p^j\mid c_ic_{i'}(h_i-h_{i'}).
 \end{aligned}
$$
Since $j>2C$ and the $h_i$ are distinct modulo $p$, the $\xi_i$ are distinct elements of $K^\times$.

Put $r=1+\lfloor1/\nu\rfloor$. For any $r$ indices, renumbered $1,\ldots,r$, the inequality $(1+\lfloor p^\nu\rfloor)^r>p-1$ gives
$$
 \prod_{i=1}^r h_i^{e_i}=\prod_{i=1}^r h_i^{e'_i}
 \ \ \text{in }H_Q,\ \ 0\le e_i,e'_i\le p^\nu,\ \ \mathbf e\ne\mathbf e'
$$
for some integer vectors $\mathbf e,\mathbf e'$. Since $L_i(1,z_0)\equiv c_i h_i\pmod Q$, the polynomial
$$
 B_0(X)=\prod_{i=1}^r\bigl(c_i^{e'_i}L_i(1,X)^{e_i}\bigr)
       -\prod_{i=1}^r\bigl(c_i^{e_i}L_i(1,X)^{e'_i}\bigr)
$$
satisfies
$$
 B_0(z_0)\equiv0\pmod Q,\ \ \deg B_0\le rp^\nu,\ \ \|B_0\|_1\le2(2p^C)^{2rp^\nu}.
$$
By \eqref{resultant}, $B_0(\theta)=0$, whence $\prod_{i=1}^r\xi_i^{e_i-e'_i}=1$.

For $\xi\in K^\times$, put
$$
 \mathbf u(\xi)=
 \left(\frac{[K_v:\Q_w]}{[K:\Q]}\log|\xi|_v\right)_{w,\,v\mid w},
$$
where $w$ runs over the places of $\Q$ and $|\cdot|_v$ extends $|\cdot|_w$. By the product formula and the height inequalities, we obtain
$$
 \begin{aligned}
 \|\mathbf u(\xi)\|_1&=2h_{\rm W}(\xi),\\
 h_{\rm W}(\xi_i)&\le h_{\rm W}(\theta)+3C\log p+\log2
 \ll_{C,k}\log p.
 \end{aligned}
$$
For any $r$ indices, numbered $1,\ldots,r$ as above, the relation $\prod_{i=1}^r\xi_i^{e_i-e'_i}=1$ gives
$$
 \sum_{i=1}^r(e_i-e'_i)\mathbf u(\xi_i)=0,\ \ \mathbf e\ne\mathbf e'.
$$
Thus the vectors $\mathbf u(\xi_i)$ span a space of dimension $<r$. If $h_{\rm W}(\xi)=0$, then all positive powers of $\xi$ have height zero. By Northcott's theorem, two of them must coincide. Since $[K:\Q]\le k$, the same theorem gives
$$
 \#K^\times_{\rm tors}\ll_k1,\ \ h_{\rm W}(\xi)\ge c_k>0\ \ (\xi\in K^\times\setminus K^\times_{\rm tors}),
$$
where $K^\times_{\rm tors}$ is the group of roots of unity in $K$. Choose one $\xi_i$ from each class of $\{\xi_1,\ldots,\xi_s\}$ modulo $K^\times_{\rm tors}$. For distinct representatives, we have
$$
 \|\mathbf u(\xi_i)-\mathbf u(\xi_{i'})\|_1
 =2h_{\rm W}(\xi_i/\xi_{i'})\ge2c_k.
$$
Taking $\rho=c_k$ and $b=\lceil2\max_i h_{\rm W}(\xi_i)/c_k\rceil$ in Lemma \ref{pack:height}, we obtain
$$
 s\ll_k\mathcal P_r(b)\ll_r(1+b)^r\ll_{C,k,r}(1+\log p)^r
 \ \ (s\ge km).
$$
Combining the two estimates for $s$ with the bound for the number of units in each direction, we find that the number of admissible $h$ is
$$
 \ll_C s(1+\log p)^R\ll_{C,\delta} p^\delta(1+\log p)^R.
$$
Since $\delta>0$ is arbitrary, this proves the lemma.
\end{proof}

Put $H=H_q$ and $Q_0=p^{\lfloor n/2\rfloor+1}$. In Lemma \ref{line} with $Q=q$ and $C=1000$, let $h_0$ be any unit corresponding to a given direction. Since $q/p^{2000}\ge Q_0$ for large $p$, the proof shows that every other unit $h$ in this direction satisfies
$$
 h/h_0\equiv x\pmod{Q_0}
$$
for some $x\in\mathcal R_{Q_0}(p^{2000})$. For each $h_0\in H$, the number of such $h\in H$ is at most $\#\mathcal R_{Q_0}(p^{2000})\ll(1+\log p)^R$ by Lemma \ref{rank} and the injectivity of $H\to H_{Q_0}$.

\begin{lem}\label{lat:count}
Let $\mathcal L\subseteq\Z^2$ be a lattice of index $D$ and $S\subseteq\mathcal L\cap([-U,U]\times[-V,V])$, where $U,V\ge1$. If $S$ contains two linearly independent vectors, then
$$
 D\,\#S\le(6U+1)(6V+1).
$$
For any basis $a,b$ of $\mathcal L$, we have $D=|\det(a,b)|$.
\end{lem}

\begin{proof}
Choose linearly independent vectors $x,y\in S$. For $w=sx+ty\in\Z^2$ with $s,t\in\R$, we have
$$
 w-\lfloor s\rfloor x-\lfloor t\rfloor y
       \in[-2U,2U]\times[-2V,2V].
$$
Taking one such representative from each coset of $\mathcal L$, we obtain $D$ disjoint translates of $S$ in $[-3U,3U]\times[-3V,3V]$. Counting integral points gives the desired bound.

Write $a=(a_1,a_2)$ and $b=(b_1,b_2)$. Choose $u,v\in\Z$ such that $ua_1+vb_1=g=(a_1,b_1)>0$. The unimodular change of basis
$$
 \begin{pmatrix}u&v\\-b_1/g&a_1/g\end{pmatrix}
 \begin{pmatrix}a_1&a_2\\b_1&b_2\end{pmatrix}
 =\begin{pmatrix}g&c\\0&h\end{pmatrix}
$$
gives the basis $(g,c),(0,h)$ of $\mathcal L$. Reducing the first coordinate modulo $g$ and then the second modulo $|h|$, we obtain a unique representative of each coset in $[0,g)\times[0,|h|)$. Thus $D=g|h|=|\det(a,b)|$.
\end{proof}

\bigskip
\section{The second moment}\label{sec:long}

In this section we estimate the second moment of $S_{\chi,n}(x)-S_{\chi,n}(x')$ for units $x,x'$ modulo $q$ with $x\equiv x'\pmod{q/p}$. By the Fricke involution and the orthogonality of additive characters, we are led to estimate a weighted sum over pairs $(m,l)$ with $m\equiv ul\pmod q$, $u\in H$. For large $m$ and $l$, we apply a sieve to the lattice points on each of a family of parallel lines.

\begin{lem}\label{lem:fricke}
Let $W_Nz=-1/(Nz)$ and write $(f|_2W_N)(z)=(Nz^2)^{-1}f(W_Nz)=\epsilon_N f(z)$, where $\epsilon_N=\pm1$. For $q\ge2$ and $(Na,q)=1$, put $a^\#\equiv-(Na)^{-1}\pmod q$. Then, for $y>0$,
$$
 F(a/q)=F(a/q+iy)-\epsilon_N F\bigl(a^\#/q+i/(Nq^2y)\bigr),
 \eqnum{split}
$$
and
$$
 F(a^\#/q)=-\epsilon_N F(a/q).
 \eqnum{fricke}
$$
\end{lem}

\begin{proof}
Choose $A,C\in\Z$ with $Aq-aNC=1$. Then $C\equiv a^\#\pmod q$ and
$$
 \sigma=\begin{pmatrix}A&a\\ NC&q\end{pmatrix}\in\Gamma_0(N),\ \ W_N\sigma^{-1}(a/q+iy)=\frac Cq+\frac{i}{Nq^2y}.
$$
Since $F'=2\pi i f$ and $(f|_2W_N)|_2\sigma^{-1}=\epsilon_N f$, the function $F(z)-\epsilon_N F(W_N\sigma^{-1}z)$ is constant. Taking $z=a/q+iy$ and letting $y\to0^+$, we see that the constant is $F(a/q)$. This proves \eqref{split}. Letting $y\to\infty$ in \eqref{split}, we obtain \eqref{fricke}.
\end{proof}

For $\chi\in\widehat{\Delta_p}$, write $S_\chi=S_{\chi,n}$ as in \eqref{s2:sum}. For $(x,\delta)\in(\Z/q\Z)^\times\times\F_p$, put
$$
 x'=x+\delta q/p,\ \ D_{\chi,n}=S_\chi(x)-S_\chi(x'),\ \ D_n=D_{\triv,n}.
 \eqnum{diffdef}
$$
Write $\varphi$ for Euler's totient function. Let $\E$ and $\Pr$ denote expectation and probability, respectively, with respect to the uniform distribution on these $p\varphi(q)$ pairs $(x,\delta)$. For a positive integer $Q$, put
$$
 \E_Q F=\frac1Q\sum_{x\bmod Q}F(x),\ \ \E_Q^*F=\frac1{\varphi(Q)}\sum_{x\bmod Q}^* F(x),
$$
where the star restricts the sum to units.

\begin{lem}\label{fibres}
For $y\in(\Z/(q/p)\Z)^\times$ and $F:(\Z/q\Z)^\times\to\mathbb C$, put
$$
 \mathcal F_y=\{x\bmod q:x\equiv y\pmod{q/p}\},\ \ P_0F(y)=\frac1p\sum_{x\in\mathcal F_y}F(x).
$$
Then we have
$$
 \E|D_{\chi,n}|^2=2\E_q^*|S_\chi|^2-2\E_{q/p}^*|P_0S_\chi|^2
 \le2\E_q^*|S_\chi|^2.
$$
If $Z:(\Z/q\Z)^\times\to\mathbb C$ satisfies $P_0Z=0$, then $\E(D_{\chi,n}\overline{Z(x)})=\E_q^*(S_\chi\overline Z)$.
\end{lem}

\begin{proof}
As $(x,\delta)$ runs through $\mathcal F_y\times\F_p$, the pair $(x,x')$ runs through $\mathcal F_y^2$ exactly once. Hence, for functions $F,G$ on $(\Z/q\Z)^\times$, we have
$$
 \E\bigl(F(x')\overline{G(x)}\bigr)
 =\frac1{\varphi(q/p)}\sum_{y\bmod q/p}^*
 \frac1{p^2}\sum_{a,b\in\mathcal F_y}F(b)\overline{G(a)}
 =\E_{q/p}^*\bigl(P_0F\,\overline{P_0G}\bigr).
$$
Expanding $|S_\chi(x)-S_\chi(x')|^2$ and taking $F=G=S_\chi$ gives the first assertion. For the second, take $F=S_\chi$, $G=Z$ and use $P_0Z=0$.
\end{proof}

For fixed $c>0$ and a family $v=(v_\eta)_{\eta\in H}$ of complex numbers with $|v_\eta|\le1$, put
$$
 b'_m=b_m e^{-cm/q},\ \ T_v(x)=\sum_{\eta\in H}v_\eta\sum_{m\ge1}b'_m e(m\eta x/q).
$$
Write $T_\chi$ for $T_v$ when $v_\eta=\chi(\eta)$, and put $\bar\chi=\chi^{-1}$. Take $c=2\pi/\sqrt N$. Since $F(-r)=\overline{F(r)}$ for $r\in\Q$, we may pair $\eta$ and $-\eta$ in \eqref{s2:sum}. Applying \eqref{split} with $a=\eta x$ and $y=1/(\sqrt Nq)$, we obtain
$$
 \begin{aligned}
 S_\chi(x)&=c_{\epsilon_\chi}\sum_{\eta\in H}\chi(\eta)F(\eta x/q)\\
 &=c_{\epsilon_\chi}\bigl(T_\chi(x)-\epsilon_N T_{\bar\chi}(x^\#)\bigr),
 \end{aligned}
 \eqnum{s5:chi}
$$
where we have used $(\eta x)^\#=\eta^{-1}x^\#$ in the second sum. Since $x\mapsto x^\#$ permutes the units modulo $q$, Lemma \ref{fibres} gives
$$
 \E|D_{\chi,n}|^2\le2\E_q^*|S_\chi|^2
 \ll\frac p{p-1}\bigl(\E_q|T_\chi|^2+\E_q|T_{\bar\chi}|^2\bigr).
$$
With $\kappa=2-2c_{\rm ST}$ as in Section \ref{sec:intro}, put
$$
 B=\max\{1+\beta,2-\kappa\beta\}.
$$
Since $L\sim p^\beta$, the bound $\E|D_{\chi,n}|^2\ll p^{B+o(1)}$ will follow if, for fixed $c>0$ and $|v_\eta|\le1$, we have
$$
 \E_q|T_v|^2\ll_c p^{1+o(1)}L+p^{2+o(1)}L^{-\kappa}.
 \eqnum{long}
$$

For $u\in H$ and a set $I$ of positive integers prime to $p$, put
$$
 \Lambda_u=\{(m,l)\in\Z^2:m\equiv ul\pmod q\},\ \ \mathcal D(I)=\sum_{u\in H}\sum_{(m,l)\in\Lambda_u\cap I^2}|b'_m b'_l|.
$$
For each $u\in H$, there are exactly $p-1$ pairs $(\eta,\eta')\in H^2$ with $\eta'=u\eta$. For each such pair, $m\eta\equiv l\eta'\pmod q$ if and only if $(m,l)\in\Lambda_u$. Hence, by orthogonality, we have
$$
 \E_q\left|\sum_{\eta\in H}v_\eta\sum_{m\in I}b'_m e(m\eta x/q)\right|^2
 \le(p-1)\mathcal D(I),
 \eqnum{s5:orth}
$$
with equality if we replace $v_\eta b'_m$ by $|b'_m|$.

Fix $u\in H$ and choose a shortest nonzero vector $(A,B_0)$ of $\Lambda_u$ in the sup norm. By the pigeonhole principle, $s=\max\{|A|,|B_0|\}\le2\sqrt q<q$, whence $AB_0\ne0$. Since $(A,B_0)$ is primitive in $\Lambda_u$, we may complete it to a basis $(A,B_0),(C,D)$. By Lemma \ref{lat:count}, we may choose the sign of $(C,D)$ so that $AD-B_0C=[\Z^2:\Lambda_u]=q$. Thus, for $(m,l)\in\Lambda_u$, we have
$$
 m=Ah+Ck,\ \ l=B_0h+Dk,\ \ Al-B_0m=qk,\ \ h,k\in\Z.
 \eqnum{lin}
$$
Put $U_0=q/p^{100}$ and suppose that $U_0\le U\le C_cqL$, where $C_c>0$ is fixed. For $U<m,l\le2U$, we have $|k|\le4sU/q$. For each $k$, the interval for $h$ has length at most $U/s$, where
$$
 U/s\ge q^{1/2}/(2p^{100})=q^{1/2-o(1)}.
 \eqnum{interval}
$$
As in the work of Holowinsky~\cite{Hol} on shifted convolution sums, we first separate the small prime factors of $m$ and $l$. Put
$$
 z=\exp\!\left(\frac L{(\log L)^5}\right),\ \ J=2\lceil(\log L)^2\rceil,\ \ \cP=\{\ell\le z:\ell\text{ prime},\ \ \ell\nmid 2pAB_0\}.
$$
Write $m=m_s m_r$ and $l=l_s l_r$, with $m_s,l_s$ the largest divisors supported on $\cP$. For $1\le|m_0|\le q^{O(1)}$, Mertens' theorem gives
$$
 \sum_{\ell\mid m_0}\frac1\ell
 \le\sum_{\ell\le L^2}\frac1\ell+O(L^{-1})\ll\log\log L,\ \ \sum_{z<\ell\le2U}\frac1\ell=5\log\log L+O(1),
$$
where $\ell$ runs over primes.

\begin{lem}\label{second:sieve}
Let $m,l$ be as in \eqref{lin}. Uniformly for $u\in H$, $U_0\le U\le C_cqL$ and $0<|k|\le4sU/q$, we have
$$
 \sum_{\substack{h\in\Z,\ \ U<m,l\le2U\\m_s,l_s\le z^J}}
 |\lambda_f(m_s)\lambda_f(l_s)|\ll (U/s)L^{-\kappa+o(1)}.
$$
\end{lem}

\begin{proof}
Fix $a,b\le z^J$ supported on $\cP$, and let $\mathcal N_k(a,b)$ count the terms with $m_s=a$ and $l_s=b$. By \eqref{lin}, we must have
$$
 Ah\equiv-Ck\pmod a,\ \ B_0h\equiv-Dk\pmod b,\ \ (a,b)\mid k,
$$
since $Al-B_0m=qk$ and $p\nmid ab$. Suppose that the two congruences are simultaneously soluble. As $(ab,AB_0)=1$, they determine a unique residue class for $h$ modulo $[a,b]=\lcm(a,b)$.

Put $\cP'=\{\ell\in\cP:\ell\nmid abk\}$. For each $\ell\in\cP'$, we require $\ell\nmid ml$. Since $\ell\nmid qk$, the congruences $m\equiv0\pmod\ell$ and $l\equiv0\pmod\ell$ determine distinct residue classes for $h$ modulo $\ell$. Let $H_0$ be the length of the interval for $h$ divided by $[a,b]$. By the Chinese remainder theorem, for $\mathcal J\subseteq\cP'$, we have
$$
 \#\{h:U<m,l\le2U,\ \ a\mid m,\ \ b\mid l,\ \ \ell\mid ml\ (\ell\in\mathcal J)\}
 =H_0\prod_{\ell\in\mathcal J}\frac2\ell+O(2^{|\mathcal J|}).
$$
Applying Bonferroni's inequality with $J$ even to exclude these residue classes, we obtain
$$
 \mathcal N_k(a,b)\ll
 \frac{U}{s[a,b]}
 \left\{\prod_{\ell\in\cP'}(1-2/\ell)+L^{-100}\right\}+z^{2J}.
 \eqnum{sieve}
$$
Indeed, $H_0\le U/(s[a,b])$, and the discrepancies and the omitted terms in the product are bounded respectively by
$$
 \sum_{j\le J}(2z)^j\ll z^{2J},\ \ 2^{-J}\prod_{\ell\in\cP'}(1+4/\ell)\ll L^{-100}.
$$
Taking $m_0=2pAB_0abk$ in the estimate preceding Lemma \ref{second:sieve}, we deduce from Mertens' theorem that
$$
 \prod_{\ell\in\cP'}(1-2/\ell)
 \ll(\log z)^{-2}\exp\!\bigl(O(\log\log L)\bigr)=L^{-2+o(1)}.
$$
On multiplying \eqref{sieve} by $|\lambda_f(a)\lambda_f(b)|$ and summing, we obtain from \eqref{interval} that the contribution of $z^{2J}$ is
$$
 \ll z^{2J}\left(\sum_{a\le z^J}d_2(a)\right)^2
 \ll z^{5J}=q^{o(1)}\ll (U/s)L^{-100}.
$$
For the main term in \eqref{sieve}, the condition $(a,b)\mid k$ implies $\ell\nmid a$ or $\ell\nmid b$ whenever $\ell\nmid k$. At $\ell\mid k$, the Euler factor is at most $\sum_{i,j\ge0}(i+1)(j+1)\ell^{-\max(i,j)}=1+O(1/\ell)$. Hence, by \eqref{st}, we obtain
$$
 \begin{aligned}
 \sum_{\substack{a,b\ \mathrm{supported\ on}\ \cP\\(a,b)\mid k}}
 \frac{|\lambda_f(a)\lambda_f(b)|}{[a,b]}
 &\ll\exp\!\bigl(O(\log\log L)\bigr)
 \prod_{\substack{\ell\in\cP\\\ell\nmid k}}
 \left(1+\frac{2|\lambda_f(\ell)|}{\ell}+O(\ell^{-2})\right)\\
 &\ll L^{2c_{\rm ST}+o(1)}.
 \end{aligned}
$$
The lemma follows on noting that $L^{-2+o(1)}L^{2c_{\rm ST}+o(1)}=L^{-\kappa+o(1)}$.
\end{proof}

\begin{lem}\label{second:lines}
Let $\eps>0$. Uniformly for $u\in H$ and $U_0\le U\le C_cqL$, we have
$$
 \frac1U\sum_{\substack{(m,l)\in\Lambda_u\cap(U,2U]^2\\
                         k\ne0,\ \ p\nmid ml}}
 |\lambda_f(m)\lambda_f(l)|
 \ll_\eps \frac Uq L^{-\kappa+2\eps+o(1)}+(1+U/q)L^{-8}.
 \eqnum{linesum}
$$
\end{lem}

\begin{proof}
Choose an integer $K$ with $K\eps>22$ and put $t_0=1/\log z$. By multiplicativity and \eqref{rs}, summing first over $m_s$ and $m_r$, respectively, we obtain
$$
 \begin{aligned}
 \sum_{m\le2U}|\lambda_f(m)|^2|\lambda_f(m_r)|^K
 &\ll U\prod_{\substack{\ell\le2U\\\ell\notin\cP}}
   \left(1+\sum_{j\ge1}\frac{(j+1)^{K+2}}{\ell^j}\right)
 \ll_K UL^{o(1)},\\
 \sum_{m\le2U}|\lambda_f(m)|^2m_s^{t_0}
 &\ll U\prod_{\ell\in\cP}\sum_{j\ge0}
       \frac{(j+1)^2}{\ell^{j(1-t_0)}}
 \ll U(\log z)^{O(1)}.
 \end{aligned}
$$
Here $\sum_{\ell\le2U,\ \ell\notin\cP}1/\ell\ll\log\log L$, and $\ell^{t_0}\le e$ for $\ell\in\cP$ with $t_0<1/4$. Let $\mathcal E$ consist of the positive integers $m\le2U$ for which $|\lambda_f(m_r)|>L^\eps$ or $m_s>z^J$. Since $z^{Jt_0}=e^J$, we have
$$
 \sum_{m\in\mathcal E}|\lambda_f(m)|^2
 \ll_\eps U\bigl(L^{-K\eps+o(1)}+e^{-J}(\log z)^{O(1)}\bigr)
 \ll_\eps UL^{-21}.
$$
For each fixed $m$, there are at most $1+U/q$ values of $l$ in $(U,2U]$ with $m\equiv ul\pmod q$, and conversely. By Cauchy's inequality and \eqref{rs}, the contribution to \eqref{linesum} from pairs with $m\in\mathcal E$ or $l\in\mathcal E$ is
$$
 \ll\frac{1+U/q}{U}
 \left(\sum_{m\in\mathcal E}|\lambda_f(m)|^2
       \sum_{l\le2U}|\lambda_f(l)|^2\right)^{1/2}
 \ll_\eps(1+U/q)L^{-10}.
$$
For the remaining pairs, $m_s,l_s\le z^J$ and $|\lambda_f(m)\lambda_f(l)|\le L^{2\eps}|\lambda_f(m_s)\lambda_f(l_s)|$. Summing the estimate of Lemma \ref{second:sieve} over $0<|k|\le4sU/q$, we see that their contribution to \eqref{linesum} is
$$
 \ll\frac{L^{2\eps}}U\frac{sU}q\frac Us L^{-\kappa+o(1)}
 =\frac Uq L^{-\kappa+2\eps+o(1)}.\eqno\hbox{\qedhere}
$$
\end{proof}

\begin{lem}\label{second:boxes}
For $X>0$, put
$$
 I_0=\{1\le m<X:p\nmid m,\ \ m\le U_0\},\ \ I_1=\{1\le m<X:p\nmid m,\ \ m>U_0\}.
$$
Uniformly in $X$, we have
$$
 p\mathcal D(I_0)\ll p^{1+o(1)}L,\ \ p\mathcal D(I_1)\ll p^{1+o(1)}+p^{2+o(1)}L^{-\kappa}.
$$
\end{lem}

\begin{proof}
For $I_0$, fix $u\in H$ and put
$$
 \mathcal B=\{(m,l)\in\Lambda_u\cap I_0^2:U\le m<2U,\ \ V\le l<2V\},
$$
where $U,V\le U_0$ are powers of two. If $\mathcal B$ contains two linearly independent vectors, then $\#\mathcal B\ll UV/q$ by Lemma \ref{lat:count}. Since $m,l<q$, either coordinate determines the other. By Cauchy's inequality and \eqref{rs}, we have
$$
 \begin{aligned}
 \sum_{(m,l)\in\mathcal B}|b'_m b'_l|
 &\ll \frac{(UV/q)^{1/2}}{(UV)^{1/2}}
    \left(\sum_{m<2U}d_2(m)^4\sum_{l<2V}d_2(l)^4\right)^{1/4}\\
 &\ll q^{-1/2}(UV)^{1/4}L^{15/2}\le p^{-50}L^{15/2}.
 \end{aligned}
$$
In every other nonempty box, the solutions lie on a line $(m,l)=j(a,b)$ with $(a,b)=1$ and $a,b,j>0$. Then $p\nmid abj$ and $a/b\equiv u\pmod q$. If $\max(a,b)>p^{100}$, the contribution of the box is $\ll p^{-45}$ by \eqref{slope}. As $u$ varies, Lemma \ref{rank} gives at most $\#\mathcal R_q(p^{100})=p^{o(1)}$ remaining ratios. Each ratio $a/b$ determines $u$ uniquely. Summing \eqref{slope} over dyadic intervals in $j$, we obtain
$$
 \sum_{j\le U_0/\max(a,b)}|b'_{aj}b'_{bj}|\ll\log q=L.
$$
Since there are $O(L^2)$ boxes for each $u$, we have
$$
 p\mathcal D(I_0)
 \ll p^2L^2(p^{-50}L^{15/2}+p^{-45})+p^{1+o(1)}L
 \ll p^{1+o(1)}L.
$$

To estimate $\mathcal D(I_1)$, choose $C_c$ so large that $p\sum_{m>C_cqL}|b'_m|\ll_c q^{-10}$ by \eqref{rs}. Cover $(U_0,C_cqL]$ by $O(\log p)$ disjoint intervals $(U,2U]$, where $U=2^rU_0$ and $r\ge0$. Put $I(U)=I_1\cap(U,2U]$. For $k=0$ in \eqref{lin}, the solutions for each $u$ lie on a single line $(m,l)=j(a,b)$. Since $U/a<j\le2U/a$, \eqref{slope} and Lemma \ref{rank} give a total contribution $\ll p\cdot p^{-45}+\#\mathcal R_q(p^{100})=p^{o(1)}$ to $\mathcal D(I(U))$. For $k\ne0$, we apply Lemma \ref{second:lines} with
$$
 |b'_m b'_l|\le U^{-1}e^{-2cU/q}|\lambda_f(m)\lambda_f(l)|.
$$
Since $(1+U/q)e^{-2cU/q}\ll_c1$, it follows that
$$
 p\mathcal D(I(U))
 \ll_{c,\eps} p^{1+o(1)}+p^2L^{-\kappa+2\eps+o(1)},
$$
uniformly in $U$. With coefficients $|b'_m|$ we have equality in \eqref{s5:orth}. Applying the triangle inequality in $L^2$ to the sums over $I(U)$ and the remaining tail, we obtain
$$
 p\mathcal D(I_1)\ll_c(\log p)^2\max_U p\mathcal D(I(U))+q^{-20}.
$$
The second bound follows since $\eps>0$ is arbitrary.
\end{proof}

We can now estimate the second moment of $D_{\chi,n}$.

\begin{prop}\label{second:prop}
Uniformly in the characters $\chi$ of $\Delta_p$, we have
$$
 \E |D_{\chi,n}|^2\ll p^{1+o(1)}L+p^{2+o(1)}L^{-\kappa}
             \ll p^{B+o(1)}.
 \eqnum{u}
$$
\end{prop}

\begin{proof}
Applying \eqref{s5:orth} to $I_0$ and $I_1$ and letting $X\to\infty$, we obtain \eqref{long} for the terms with $p\nmid m$ by Lemma \ref{second:boxes}. For $m=pk$, the Hecke relations and \eqref{rs} give $\sum_{k\le X}|\lambda_f(pk)|^2\ll X$. By orthogonality modulo $q/p$ and Cauchy's inequality, we have
$$
 \begin{aligned}
 \E_q\left|\sum_{k\ge1}b'_{pk}e(pk\eta x/q)\right|^2
 &=\sum_{a\bmod q/p}\left|\sum_{\substack{k\ge1\\ k\equiv a\bmod q/p}}b'_{pk}\right|^2\\
 &\ll_c\sum_{k\ge1}|b_{pk}|^2e^{-cpk/q}\ll_c p^{-1}L,
 \end{aligned}
$$
since the sum of $e^{-cpk/q}$ over any residue class modulo $q/p$ is at most $(1-e^{-c})^{-1}$. By the triangle inequality in $L^2$, the mean square of the sum over $\eta\in H$ of the terms with $p\mid m$ is $\ll_c(p-1)^2p^{-1}L\ll_c pL$. This proves \eqref{long}. The assertion now follows from \eqref{s5:chi} and Lemma \ref{fibres}.
\end{proof}

For $\chi=\triv$, we can also argue directly with finite sums. Indeed,
$$
 x\equiv x'\pmod{q/p},\ \ p\mid m
 \ \ \Longrightarrow\ \
 mx\equiv mx',\ \ mx^\#\equiv m(x')^\#\pmod q.
$$
Thus the terms with $p\mid m$ cancel on subtracting the two expansions in \eqref{s5:chi}. For $c=2\pi/\sqrt N$, put
$$
 \widetilde T_X(x)=\Re\sum_{\eta\in H}\sum_{m\in I_0\cup I_1}b'_m e(m\eta x/q).
$$
By \eqref{s5:orth} and Lemma \ref{second:boxes}, uniformly in $X$, we have
$$
 \E_q^*|\widetilde T_X|^2\le2p\sum_{j=0}^1\mathcal D(I_j)\ll p^{B+o(1)}.
$$
By absolute convergence,
$$
 D_n=c_+\lim_{X\to\infty}\bigl(\widetilde T_X(x)-\widetilde T_X(x')-\epsilon_N(\widetilde T_X(x^\#)-\widetilde T_X((x')^\#))\bigr).
$$
Since $x,x',x^\#,(x')^\#$ are all uniformly distributed on the units modulo $q$, \eqref{u} follows for $\chi=\triv$.

\bigskip
\section{The correlation of the two sums}\label{sec:detect}

In this section we construct a short Fourier sum and estimate its correlation with $D_{\chi,n}$. The choice of primes in Lemma \ref{lem:detectprimes} ensures that only the diagonal contributes to the main term. We shall use the same primes in Section \ref{sec:four} to estimate the fourth moment of the short sum.

Recall that $Q_0=p^{\lfloor n/2\rfloor+1}$. Since $\log Q_0\sim\log(q/Q_0)\sim L/2$ and $L_M=o(L)$, we have $Q_0\mid q/p$ and $q/Q_0>6M^3$ for large $p$. Thus, for $h\ge0$, we have
$$
 p^h\le6M^3,\ \ p^ha\equiv p^hb\pmod q
 \ \ \Longrightarrow\ \ a\equiv b\pmod{Q_0}.
 \eqnum{s6:reduce}
$$

\begin{lem}\label{lem:detectprimes}
For all sufficiently large $p$, there is a set $\cS$ of fewer than $R$ primes $\ell\le M^4$, $\ell\ne p$, with the following property. For $d_{\cS}=\prod_{\ell\in\cS}\ell$ and $Q\in\{Q_0,q/p,q\}$, we have
$$
 \left.
 \begin{gathered}
 a,b\in\Z_{>0},\ \ (ab,pd_{\cS})=1,\\
 \htn(a/b)\le M^4,\ \ a/b\bmod Q\in H_Q
 \end{gathered}
 \right\}\ \ \Longrightarrow\ \ a=b.
 \eqnum{piv}
$$
Moreover, for $u,v\in\mathcal R_{Q_0}(M)$, we have
$$
 v_\ell(u)=v_\ell(v)\ \ (\ell\in\cS)
 \ \ \Longrightarrow\ \ u=\pm v.
$$
\end{lem}

\begin{proof}
Apply Lemma \ref{rank} with $Q=Q_0$ and $C=4$. The valuations at fewer than $R$ primes $\ell\le M^4$, $\ell\ne p$, determine each element of $\mathcal R_{Q_0}(M^4)$ up to sign. Let $\cS$ be the set of these primes. Since $Q_0\mid Q$, the hypotheses of \eqref{piv} give
$$
 a/b\in\mathcal R_{Q_0}(M^4),\ \ v_\ell(a/b)=v_\ell(1)=0\ \ (\ell\in\cS),
$$
so that $a/b=1$ by positivity. The last assertion follows from $M\le M^4$.
\end{proof}

Henceforth we choose $\cS$ as in Lemma \ref{lem:detectprimes}, independently of $\chi$. Fix a smooth nonincreasing function $w$ on $[0,\infty)$ with $w=1$ on $[0,1/2]$ and $w=0$ on $[1,\infty)$. Denote
$$
 W_M(m)=w(m/M)-w(m/\sqrt M),\ \ G(v)=\sum_{\substack{m\ge1\\(m,pd_{\cS})=1}}b_mW_M(m)e(mv).
 \eqnum{shortsum}
$$
We also put
$$
 J_M=\sum_{(m,pd_{\cS})=1}|b_m|^2W_M(m).
$$
By the definition of $w$, we have $0\le W_M\le1$, $\supp W_M\subseteq[\sqrt M/2,M]$ and $W_M=1$ on $[\sqrt M,M/2]$.

\begin{lem}\label{lem:detectmass}
For $K=1+24c_f+8/c_f$ and all sufficiently large $p$, we have
$$
 J_M\ge\frac{Y}{2K\,112^R}\gg L_M,\ \ \sum_m|b_mW_M(m)|^2\le(1+26c_f)Y.
$$
\end{lem}

\begin{proof}
For a finite set $\mathcal F$ of primes, put
$$
 g(k)=\min(1,M^{-1/3}\sqrt k),\ \ A(\mathcal F)=\sum_{\substack{k\le M/2\\\ell\nmid k\ (\ell\in \mathcal F)}}|b_k|^2g(k).
$$
For a prime $\ell\notin \mathcal F$, write $k=\ell^ja$ with $\ell\nmid a$. Since $g(\ell^ja)\le\ell^{j/2}g(a)$, it follows from multiplicativity and \eqref{rs} that
$$
 \begin{aligned}
 A(\mathcal F)&\le A(\mathcal F\cup\{\ell\})\sum_{j\ge0}|b_{\ell^j}|^2\ell^{j/2}\\
 &\le A(\mathcal F\cup\{\ell\})\sum_{j\ge0}(j+1)^2(3/4)^j
 =112\,A(\mathcal F\cup\{\ell\}).
 \end{aligned}
$$
Here we have used $\sum_{j\ge0}(j+1)^2x^j=(1+x)/(1-x)^3$ at $x=3/4$. Put $\mathcal F_0=\cS\cup\{p\}$. Since $g(k)\le M^{-1/12}=2^{-t}$ for $k<\sqrt M$ and $g(k)=1$ for $k\ge M^{2/3}$, we have
$$
 \sum_{M^{2/3}\le k\le M/2}|b_k|^2\le A(\varnothing)\le112^{|\mathcal F_0|}A(\mathcal F_0),\ \ A(\mathcal F_0)\le J_M+2^{-t}\sum_{k\le M/2}|b_k|^2.
$$
It follows that
$$
 J_M\ge112^{-|\mathcal F_0|}\sum_{M^{2/3}\le k\le M/2}|b_k|^2
         -2^{-t}\sum_{k\le M/2}|b_k|^2.
 \eqnum{moving}
$$
Since $k|b_k|^2=|\lambda_f(k)|^2$, partial summation in \eqref{rs} gives
$$
 \sum_{M^{2/3}\le k\le M/2}|b_k|^2\sim\frac{c_f}3 L_M,\ \ \sum_{k<M}|b_k|^2\sim c_f L_M.
$$
As $L_M\sim12(\log2)Y$, the first sum is at least $Y/K$ and the second is at most $\min(K,1+26c_f)Y$ for all sufficiently large $p$. The upper bound follows from $0\le W_M\le1$. Since $\#\mathcal F_0\le R$, we obtain from \eqref{moving} that
$$
 J_M\ge\frac{Y}{K\,112^R}-2^{-t}KY\ge\frac{Y}{2K\,112^R}.\eqno\hbox{\qedhere}
$$
\end{proof}

Write $\one_A$ for the indicator of a condition $A$. For $p\nmid d$, put $(U_dF)(x)=F(dx)$ for functions $F$ on $\Z/q\Z$ or on $(\Z/q\Z)^\times$. Define
$$
 P=\prod_{\ell\in\cS}\left(1-b_\ell U_\ell+\frac{\one_{\ell\nmid N}}{\ell}U_\ell^2\right),\ \ Y_\chi(x)=\sum_{\eta\in H}\chi(\eta)G(\eta x/q),\ \ Z_\chi=P^*Y_\chi,
$$
where $P^*$ denotes the adjoint of $P$ with respect to $\langle F_1,F_2\rangle=\E_q(F_1\overline{F_2})$. Expanding the product defining $P$ and using $U_aU_b=U_{ab}$, we obtain $P=\sum_{d\mid d_{\cS}^2}c_dU_d$ with $c_d\in\R$. Put $c_d=0$ for $d\nmid d_{\cS}^2$. By \eqref{rs}, we have
$$
 \#\{d:c_d\ne0\}\le3^R,\ \ |c_d|\le2^Rd^{-1/2},\ \ \sum_d|c_d|\le4^R.
$$
For $p\nmid d$, let $d^{-1}$ denote the inverse of $d$ modulo $q$. Multiplication by $d$ permutes both the complete and the reduced residue systems modulo $q$. Hence $U_d^*=U_{d^{-1}}$ for either average, and
$$
 Z_\chi=P^*Y_\chi=\sum_{d\mid d_{\cS}^2}c_dU_{d^{-1}}Y_\chi.
$$
For $\mathcal E\in\{\E_q,\E_q^*\}$, the triangle inequality gives
$$
 \bigl(\mathcal E|Z_\chi|^4\bigr)^{1/4}
 \le\sum_d|c_d|\bigl(\mathcal E|Y_\chi|^4\bigr)^{1/4}
 \le4^R\bigl(\mathcal E|Y_\chi|^4\bigr)^{1/4}.
 \eqnum{s6:adjoint}
$$
By multiplicativity and the Hecke relations, we have
$$
 \sum_{j\ge0}b_{\ell^j}X^j
 =\left(1-b_\ell X+\frac{\one_{\ell\nmid N}}{\ell}X^2\right)^{-1},\ \ \sum_{d\mid l}c_db_{l/d}=b_l\one_{(l,d_{\cS})=1}.
 \eqnum{conv}
$$

\begin{prop}\label{prop:correlation}
Uniformly in $\chi$, we have
$$
 \frac{\E(D_{\chi,n}\overline{Z_\chi(x)})}{c_{\epsilon_\chi}}
 =(p-1)J_M+o(1).
$$
In particular, we have
$$
 \bigl|\E(D_{\chi,n}\overline{Z_\chi(x)})\bigr|\gg pL_M.
 \eqnum{v}
$$
\end{prop}

\begin{proof}
Each frequency $a=m\eta d^{-1}$ of $Z_\chi$ is prime to $p$. Thus $\sum_{h\bmod p}e(ah/p)=0$ and $P_0Z_\chi=0$. Applying Lemma \ref{fibres} with $Z=Z_\chi$ and using $Z_\chi=P^*Y_\chi$, we obtain
$$
 \E(D_{\chi,n}\overline{Z_\chi(x)})
 =\E_q^*(S_\chi\overline{Z_\chi})
 =\E_q^*((PS_\chi)\overline{Y_\chi}).
 \eqnum{adj}
$$
By \eqref{s5:chi}, we have
$$
 (PS_\chi)(x)=c_{\epsilon_\chi}\sum_{d\mid d_{\cS}^2}c_d\sum_{\eta\in H}\chi(\eta)F(d\eta x/q).
$$
We apply \eqref{split} with $a=d\eta x$ and $y=q^{-3/2}$. Let $j$ and $m$ denote the Fourier indices in the expansions of $F$ and $G$, respectively, and let $\eta'$ denote the index in the sum defining $Y_\chi$. For the second term of \eqref{split}, we use Weil's bound \cite[Corollary 11.12]{IK}. Since $(m\eta',q)=1$, $d_2(q)=n+1$ and $q/\varphi(q)\le2$, we have
$$
 \frac1{\varphi(q)}\sum_{x\bmod q}^*
 e\left(\frac{-m\eta'x-j(Nd\eta x)^{-1}}q\right)\ll(n+1)q^{-1/2},
$$
where the inverse is taken modulo $q$. Since $n+1=q^{o(1)}$ and $b_j\ll_\eps j^{-1/2+\eps}$ by \eqref{rs}, the contribution of this term to \eqref{adj} is
$$
 \ll_\eps p^2M^{1/2+\eps}(n+1)q^{-1/2}
 \sum_{j\ge1}j^{-1/2+\eps}e^{-2\pi j/(N\sqrt q)}
 \ll_\eps p^2M^{1/2+\eps}q^{-1/4+2\eps}=o(1)
$$
for sufficiently small fixed $\eps>0$.

For the first term of \eqref{split}, we use the identity
$$
 \E_q^*e(kx/q)
 =\frac{p}{p-1}\one_{q\mid k}-\frac{1}{p-1}\one_{q/p\mid k},\ \ k=dj\eta-m\eta'.
$$
For $Q\in\{q,q/p\}$, reduction modulo $Q$ identifies $H$ with $H_Q$. Thus, for every $u\in H_Q$, we have
$$
 \#\{(\eta,\eta')\in H^2:\eta'\equiv u\eta\pmod Q\}=p-1.
$$
For each such pair we have $\chi(\eta)\overline{\chi(\eta')}=\overline{\chi(u)}$ and $Q\mid k\Longleftrightarrow dj\equiv um\pmod Q$. It follows from \eqref{adj} that
$$
 \frac{\E(D_{\chi,n}\overline{Z_\chi(x)})}{c_{\epsilon_\chi}}
 =\frac{p}{p-1}C_q-\frac1{p-1}C_{q/p}+o(1),
 \eqnum{corr}
$$
where
$$
 C_Q=(p-1)\sum_{u\in H_Q}\overline{\chi(u)}
 \sum_{\substack{m\le M\\(m,pd_{\cS})=1}}b_mW_M(m)
 \sum_d c_d\sum_{\substack{j\ge1\\dj\equiv um\pmod Q}}
 b_je^{-2\pi j/q^{3/2}}.
$$
Fix $d\mid d_{\cS}^2$, $m$ and $u$. Since $p\nmid d$, the congruence $dj\equiv um\pmod Q$ determines a single residue class for $j$ modulo $Q$. Estimating the first term with $dj>M^4$ separately and bounding the remaining sum by an integral, we obtain
$$
 \begin{aligned}
 |c_d|\sum_{\substack{dj>M^4\\dj\equiv um\pmod Q}}
 |b_j|e^{-2\pi j/q^{3/2}}
 &\ll_{R,\eps} d^{-1/2}
 \left\{(M^4/d)^{-1/2+\eps}+\frac{q^{3/4+2\eps}}{Q}\right\}\\
 &\ll_{R,\eps} M^{-2+4\eps}+\frac{q^{3/4+2\eps}}{Q}.
 \end{aligned}
$$
This estimate holds also for $d>M^4$. Since $p=M^{o(1)}$, $M=q^{o(1)}$ and $Q\ge q/p$, the total contribution of the terms with $dj>M^4$ to $C_Q$ is
$$
 \ll_{R,\eps} p^2M^{1/2+\eps}
 \left(M^{-2+4\eps}+\frac{q^{3/4+2\eps}}{Q}\right)=o(1).
$$
For $dj\le M^4$, we use $1-e^{-2\pi j/q^{3/2}}\ll M^4/q^{3/2}$. The resulting error in $C_Q$ is
$$
 \ll_{R,\eps} p^2M^{1/2+\eps}\frac{M^4}{q^{3/2}}
 \sum_{j\le M^4}|b_j|
 \ll_{R,\eps}\frac{p^2M^{13/2+5\eps}}{q^{3/2}}=o(1).
$$
Put $l=dj$. Since $l\equiv um\pmod Q$ implies $p\nmid l$, the convolution identity \eqref{conv} gives
$$
 C_Q=(p-1)\sum_{u\in H_Q}\overline{\chi(u)}
 \sum_{\substack{m\le M,\ \ l\le M^4\\(ml,pd_{\cS})=1\\l\equiv um\pmod Q}}
 b_mW_M(m)b_l+o(1).
 \eqnum{diagform}
$$
For each pair $l,m$ in \eqref{diagform}, we have
$$
 \htn(l/m)\le M^4,\ \ (lm,pd_{\cS})=1,\ \ l/m\equiv u\pmod Q.
$$
By \eqref{piv}, we obtain $l=m$ and hence $u=1$. Thus $C_Q=(p-1)J_M+o(1)$ for both $Q=q$ and $Q=q/p$. Substitution in \eqref{corr} proves the asserted asymptotic formula. The lower bound \eqref{v} now follows from Lemma \ref{lem:detectmass}.
\end{proof}

For the trivial character, Proposition \ref{prop:correlation} and \eqref{adj} give
$$
 \left|\frac{\E_q^*(S_n\overline{Z_\triv})}{c_+}-(p-1)J_M\right|\le1
$$
for all sufficiently large $p$. It follows from Lemma \ref{lem:detectmass} and \eqref{s6:adjoint} that
$$
 \frac{|\E(D_n\overline{Z_\triv(x)})|}{c_+}
 \ge\frac{(p-1)Y}{2K\,112^R}-1\ge p^{1+\alpha-\eps},\ \ 
 \E_q^*|Z_\triv|^4\le4^{4R}\E_q^*|Y_\triv|^4
$$
for any fixed $\eps>0$ and all sufficiently large $p$.

\bigskip
\section{The fourth moment of the short sum}\label{sec:four}

We now estimate the fourth moment of $Z_\chi$. In view of \eqref{s6:adjoint}, it suffices to estimate the fourth moment of $Y_\chi$. We partition $H$ according to the heights of the ratios $\eta/\eta'$ modulo $Q_0$. Within each class we use the valuations at the primes in $\cS$ chosen in Lemma \ref{lem:detectprimes}. For four mutually separated classes we reduce the problem to counting lattice points.

For $1\le s<\infty$, put
$$
 \|F\|_{s,q}^s=\frac{1}{\varphi(q)}\sum_{x\bmod q}|F(x)|^s,\ \ \|F\|_s^s=\int_{\T}|F(v)|^s\dd v,\ \ \T=\R/\Z,
$$
where $x$ runs over all residue classes and $\dd v$ is the probability measure on $\T$ induced by Lebesgue measure. We use $\|\cdot\|_\infty$ for the supremum norm.

\subsection{The fourth moment on a ball}

\begin{lem}\label{four:kernel}
For the trigonometric polynomial $G$ defined in \eqref{shortsum}, we have $\|G\|_4^2\ll_R 1+L_M$.
\end{lem}

\begin{proof}
For $X\ge1$ and $J=\lceil\log_2 X\rceil$, put
$$
 \begin{aligned}
 V_j(s)&=(w(s/2)-w(s))w(2^js/X),\\
 g_j(v)&=\sum_{m\ge1}b_mV_j(m/2^j)e(mv),\\
 G_X^0(v)&=\sum_{m\ge1}b_mw(m/X)e(mv)=\sum_{j=0}^Jg_j(v).
 \end{aligned}
$$
The last equality follows by telescoping. Extending $V_j$ by zero for $s<0$, we have
$$
 \supp V_j\subseteq[1/2,2],\ \ \|V_j^{(a)}\|_\infty\ll_a1\ \ (a\ge0),
$$
uniformly in $j$ and $X$. For each $j$, let $g$ be the Schwartz function given by
$$
 \int_\R g(t)e(st)\dd t=V_j(s)e^{2\pi s}/s,\ \ \|g\|_{L^1(\R)}\ll1,
$$
where the quotient is taken to be zero at $s=0$. The bound for $\|g\|_{L^1(\R)}$ follows by integrating by parts twice. Substituting the Fourier expansion of $f$ and using $b_m=a_m/m$, we obtain
$$
 \sum_{m\ge1}b_m V_j(m/U)e(mv)
 =\frac1U\int_\R g(t)f\left(v+\frac{t+i}{U}\right)\dd t
 \ (U\ge1).
 \eqnum{wave}
$$
Since $f$ is a cusp form of weight two, $y|f(v+iy)|\ll1$. Taking $U=2^j$ in \eqref{wave}, we obtain $\|g_j\|_\infty\ll1$. Put $h_j=g_j+2\sum_{0\le k<j}g_k$. By Parseval's identity and partial summation in \eqref{rs}, we have
$$
 (G_X^0)^2=\sum_{j=0}^Jg_jh_j,\ \ \|h_j\|_2^2\ll\sum_{m\le2^{j+1}}|b_m|^2\ll1+j.
$$
The frequencies of $g_jh_j$ lie in $[2^{j-1},2^{j+2}]$. Since each frequency belongs to at most four such intervals, Parseval's identity gives
$$
 \|G_X^0\|_4^4=\left\|\sum_{j=0}^J g_jh_j\right\|_2^2
 \le4\sum_{j=0}^J\|g_j\|_\infty^2\|h_j\|_2^2
 \ll\sum_{j=0}^J(1+j)\ll(1+\log X)^2.
$$
Put $G_X^0=0$ for $0<X<1$ and $c_x=0$ for $x\notin\Z$. Including the Euler factor at $p$ in \eqref{conv} and recalling that $p\nmid N$, we obtain
$$
 \begin{aligned}
 c'_d&=c_d-b_pc_{d/p}+p^{-1}c_{d/p^2},
 &\#\{d:c'_d\ne0\}&\le3^{R+1},\\
 G(v)&=\sum_d c'_d\bigl(G^0_{M/d}(dv)-G^0_{\sqrt M/d}(dv)\bigr),
 &\sum_d|c'_d|&\le4^{R+1}.
 \end{aligned}
$$
Since $v\mapsto dv$ preserves Haar measure on $\T$, the triangle inequality gives $\|G\|_4\ll_R(1+L_M)^{1/2}$.
\end{proof}

\begin{lem}\label{four:valuations}
Let $F$ be a trigonometric polynomial with zero constant term. For a finite set $\cS$ of primes and $\mathbf j\in\Z_{\ge0}^{\cS}$, let $F_{\mathbf j}$ be the sum over frequencies $n$ with $(v_\ell(n))_{\ell\in\cS}=\mathbf j$. Then we have
$$
 \|F\|_4\le 2^{|\cS|}
 \left(\sum_{\mathbf j}\|F_{\mathbf j}\|_4^2\right)^{1/2}.
 \eqnum{mart}
$$
\end{lem}

\begin{proof}
For $\cS=\{\ell\}$, put
$$
 F_{>j}(v)=\sum_{k>j}F_k(v)
 =\frac1{\ell^{j+1}}\sum_{a\bmod\ell^{j+1}}
 F\left(v+\frac{a}{\ell^{j+1}}\right).
$$
Write $a=F_j$ and $b=F_{>j}$. The function $b$ has period $\ell^{-j-1}$, whereas the average of $a$ over the above translates is zero. Hence $\int_\T a\bar b|b|^2\dd v=0$. Integrating
$$
 |a+b|^4\le |b|^4+4\Re(a\bar b)|b|^2+8|a|^2|b|^2+3|a|^4
$$
and applying Cauchy's inequality, we obtain
$$
 \|F_j+F_{>j}\|_4^4
 \le\|F_{>j}\|_4^4+8\|F_j\|_4^2\|F_{>j}\|_4^2+3\|F_j\|_4^4
 \le\bigl(\|F_{>j}\|_4^2+4\|F_j\|_4^2\bigr)^2.
$$
Writing $F_{>-1}=F$ and taking square roots, we obtain
$$
 \|F_{>j-1}\|_4^2-\|F_{>j}\|_4^2\le4\|F_j\|_4^2
 \ \ \Longrightarrow\ \ \|F\|_4^2\le4\sum_{j\ge0}\|F_j\|_4^2,
$$
where we have summed over $j\ge0$ and used the fact that $F_{>j}=0$ for all sufficiently large $j$. Applying this estimate successively to the primes in $\cS$ gives \eqref{mart}. The same argument applies to any finite subgroup of $\T$ containing all the translates of zero used above.
\end{proof}

For $\eta,\eta'\in H$, put
$$
 d(\eta,\eta')=\min_{\substack{u\in\Q^\times\\
             u\equiv\eta/\eta'\bmod Q_0}}\log\htn(u).
$$
Since $\htn(u^{-1})=\htn(u)$ and $\htn(uv)\le\htn(u)\htn(v)$, $d$ is a pseudometric with $d(\eta,-\eta)=0$.

\begin{lem}\label{cluster}
Let $\cB\subseteq H$ be contained in a ball of radius $L_M$ centred at $\eta_0$. For $|v_\eta|\le1$, put
$$
 Y_{\cB}(x)=\sum_{\eta\in \cB}v_\eta G(\eta x/q).
$$
Then $\|Y_{\cB}\|_{4,q}^2\ll |\cB|(1+L_M)$.
\end{lem}

\begin{proof}
Suppose that $\cB\ne\varnothing$. For each $\eta\in \cB$, choose a reduced fraction $r_\eta$ representing $\eta/\eta_0$ modulo $Q_0$ with $\htn(r_\eta)\le M$. Write
$$
 r_\eta=\frac{a_\eta}{h_\eta},\ \ h_\eta>0,\ \ D=\lcm_{\eta\in \cB}h_\eta,\ \ d_\eta=Dr_\eta\in\Z\setminus\{0\}.
$$
For $0\le x_0<q/Q_0$, put
$$
 \theta_\eta=\eta x_0/q,\ \ F_{x_0}(v)=\sum_{\eta\in \cB}v_\eta G(d_\eta v+\theta_\eta).
$$
We claim that
$$
 \frac1{Q_0}\sum_{u\bmod Q_0}
 \left|Y_{\cB}\left(x_0+\frac q{Q_0}u\right)\right|^4
 =\int_\T|F_{x_0}(v)|^4\dd v.
 \eqnum{torus}
$$
Indeed, let $\eta_i\in \cB$ and let $m_i$ run over the frequencies of $G$ for $1\le i\le4$. Put $(\epsilon_1,\ldots,\epsilon_4)=(1,1,-1,-1)$. On expanding the left hand side of \eqref{torus} and summing over $u$, we obtain the condition $\sum_i\epsilon_i m_i\eta_i\equiv0\pmod{Q_0}$. Dividing by $\eta_0$, we have
$$
 \begin{aligned}
 \sum_i\epsilon_i m_i r_{\eta_i}\equiv0\pmod{Q_0}
 &\Longleftrightarrow \sum_i\epsilon_i m_i a_{\eta_i}
             \prod_{j\ne i}h_{\eta_j}=0\\
 &\Longleftrightarrow \sum_i\epsilon_i m_i d_{\eta_i}=0,
 \end{aligned}
$$
since the middle sum has absolute value at most $4M^5<Q_0$. The last equality is precisely the condition obtained by integration in \eqref{torus}. Here no bound on $D$ is needed. By orthogonality, the integral is also the average over any finite subgroup of $\T$ of order greater than $4\max_{\eta,m}|md_\eta|$, where $m$ runs over the frequencies of $G$.

Since $r_\eta\in\mathcal R_{Q_0}(M)$ and $d_\eta=Dr_\eta$, Lemma \ref{lem:detectprimes} and the injectivity of $H\to H_{Q_0}$ give
$$
 v_\ell(d_\eta)=v_\ell(d_{\eta'})\ (\ell\in\cS)
 \ \Longrightarrow\ r_\eta=\pm r_{\eta'}
 \ \Longrightarrow\ \eta=\pm\eta'.
$$
Since $(m,d_{\cS})=1$ for every frequency $m$ of $G$, we have $v_\ell(md_\eta)=v_\ell(d_\eta)$ for $\ell\in\cS$. Thus each sum $(F_{x_0})_{\mathbf j}$ in Lemma \ref{four:valuations} involves at most two values of $\eta$. Applying \eqref{mart} to $F_{x_0}$ and then Lemma \ref{four:kernel} to $G$, we obtain
$$
 \|F_{x_0}\|_4^2
 \ll_R\sum_{\eta\in \cB}\|G(d_\eta v+\theta_\eta)\|_4^2
 =|\cB|\|G\|_4^2\ll_R|\cB|(1+L_M).
$$
Averaging \eqref{torus} over $x_0$ and using $q/\varphi(q)\le2$, we conclude that
$$
 \|Y_{\cB}\|_{4,q}^4=\frac{Q_0}{\varphi(q)}\sum_{0\le x_0<q/Q_0}\|F_{x_0}\|_4^4
 \ll_R |\cB|^2(1+L_M)^2.\eqno\hbox{\qedhere}
$$
\end{proof}

\subsection{Neighbouring pairs and separated quadruples}

Choose a maximal family of centres $\xi_i$ with $d(\xi_i,\xi_j)>L_M$ for $i\ne j$. Let $B_i$ consist of those $\eta\in H$ for which $i$ is the least index with $d(\eta,\xi_i)\le L_M$. Then
$$
 H=\coprod_iB_i,\ \ B_i=-B_i.
$$
Write $i\sim j$ if $d(\xi_i,\xi_j)\le6L_M$. In particular, $i\sim i$. By the triangle inequality,
$$
 i\not\sim j,\ \ \eta\in B_i,\ \ \eta'\in B_j
 \ \Longrightarrow\ d(\eta,\eta')>4L_M.
$$
Fix $i$. For each $j\sim i$, choose $u_j\in\mathcal R_{Q_0}(M^6)$ with $u_j\equiv\xi_j/\xi_i\pmod{Q_0}$. Then
$$
 \|\mathbf v(u_j)\|_1\le12L_M,\ \ \|\mathbf v(u_j)-\mathbf v(u_k)\|_1
 \ge\log\htn(u_j/u_k)>L_M\ (j\ne k).
$$
By Lemma \ref{rank} with $Q=Q_0$ and $C=6$, the vectors $\mathbf v(u_j)$ span a space of dimension $<R$. Applying Lemma \ref{pack:height} with $(r,b,\rho)=(R,12,L_M)$, we obtain
$$
 D_*=\max_i\#\{j:j\sim i\}\le\mathcal P_R(12)\ll_{\alpha,\beta}1.
$$

Take $v_\eta=\chi(\eta)$ and put
$$
 y_i=Y_{B_i},\ \ Y_\chi=\sum_i y_i,\ \ V(x)=\sum_i|y_i(x)|^2.
$$
Let $\mathcal N$ be the contribution to $\|Y_\chi\|_{4,q}^4$ from terms $y_{i_1}y_{i_2}\overline{y_{i_3}y_{i_4}}$ with $i_a\sim i_b$ for some $a<b$.

\begin{lem}\label{four:neighbours}
We have
$$
 |\mathcal N|\le63D_*\|V\|_{2,q}
 \bigl(\|Y_\chi\|_{4,q}^2+D_*\|V\|_{2,q}\bigr),
 \eqnum{incl}
$$
where $\|V\|_{2,q}\ll p(1+L_M)$.
\end{lem}

\begin{proof}
Expanding $1-\prod_{1\le a<b\le4}(1-\one_{i_a\sim i_b})$, we obtain $2^6-1=63$ terms. In each term, fix two indices $i,j$ subject to a prescribed relation $i\sim j$. If the remaining indices $k,l$ are also required to satisfy $k\sim l$, the sum over $k,l$ is bounded in absolute value by
$$
 \sum_{k\sim l}|y_ky_l|
 \le\tfrac12\sum_{k\sim l}(|y_k|^2+|y_l|^2)\le D_*V(x).
$$
If no relation between $k$ and $l$ is prescribed, the sums over $k$ and $l$ separate. Each unrestricted sum has modulus $|Y_\chi(x)|$. Each restricted sum has at most $D_*$ terms and hence modulus at most $(D_*V(x))^{1/2}$. Summing over $i\sim j$, we find that in either case the contribution for fixed $x$ is bounded in absolute value by
$$
 \sum_{i\sim j}|y_i y_j|\bigl(|Y_\chi(x)|^2+D_*V(x)\bigr)
 \le D_*V(x)\bigl(|Y_\chi(x)|^2+D_*V(x)\bigr).
$$
Summing over $x$ and applying Cauchy's inequality to $V(x)|Y_\chi(x)|^2$ gives \eqref{incl}. By Lemma \ref{cluster}, we have
$$
 \|V\|_{2,q}\le\sum_i\|y_i\|_{4,q}^2
 \ll(1+L_M)\sum_i|B_i|=(p-1)(1+L_M).\eqno\hbox{\qedhere}
$$
\end{proof}

Let $\mathcal T$ consist of the quadruples $\boldsymbol\eta\in H^4$ with $\eta_a\in B_{i_a}$ and $i_a\not\sim i_b$ for all $a<b$. Put
$$
 \begin{aligned}
 \Lambda_{\boldsymbol\eta}
 &=\left\{\mathbf m\in\Z^4:
       \sum_{i=1}^4\eta_i m_i\equiv0\pmod q\right\},\\
 \cA_{\boldsymbol\eta}
 &=\left\{\mathbf m\in\Lambda_{\boldsymbol\eta}:
       \sqrt M/2\le m_i\le M,\ \ (m_i,pd_{\cS})=1\ (1\le i\le4)\right\},\\
 I(\boldsymbol\eta)
 &=\sum_{\mathbf m\in\cA_{\boldsymbol\eta}}
           \prod_{i=1}^4|b_{m_i}W_M(m_i)|.
 \end{aligned}
 \eqnum{lattice}
$$
For $z\in H$, let $\mathcal H(z)$ consist of the $h\in H$ for which there exist integers $a,b,c$ satisfying
$$
 ch\equiv a+bz\pmod q,\ \ |a|,|b|\le p^{1000},\ \ 0<|c|\le p^{1000}.
$$

\begin{lem}\label{four:separated}
We have
$$
 \#\{\boldsymbol\eta\in\mathcal T:I(\boldsymbol\eta)>p^{-4}\}
 \le |H|^2\max_z|\mathcal H(z)|^2\le p^{2+o(1)}.
$$
For each such quadruple, we have
$$
 I(\boldsymbol\eta)\le
 \left(\sum_m|b_mW_M(m)|^2\right)^2\ll L_M^2.
$$
\end{lem}

\begin{proof}
Fix $\boldsymbol\eta\in\mathcal T$ with $\cA_{\boldsymbol\eta}\ne\varnothing$ and put $W=\langle\cA_{\boldsymbol\eta}\rangle_\Q$. Let $A$ be a matrix whose four rows belong to $\cA_{\boldsymbol\eta}$. By \eqref{lattice}, $A\boldsymbol\eta^{\,t}\equiv0\pmod q$. Since each $\eta_i$ is a unit, it follows that
$$
 q\mid\det A,\ \ |\det A|\le24M^4<q.
$$
Hence $\dim W\le3$.

Suppose that $\dim W=3$. Choose three linearly independent rows in $\cA_{\boldsymbol\eta}$ and let $\mathbf c_i$ be the columns of the resulting matrix. Put $A_i=(-1)^{i+1}\det(\mathbf c_1,\ldots,\widehat{\mathbf c_i},\ldots,\mathbf c_4)$, omitting the $i$th column. For $\{i,j,k,l\}=\{1,2,3,4\}$, we have $\det(\sum_a\eta_a\mathbf c_a,\mathbf c_k,\mathbf c_l)\equiv0\pmod q$. Thus
$$
 A_i\eta_j\equiv A_j\eta_i\pmod q,\ \ |A_i|\le6M^3.
$$
Since some $A_i\ne0$ and $6M^3<q/Q_0$, all the $A_i$ have the same finite $p$-adic valuation. Cancelling the common power of $p$ by \eqref{s6:reduce}, we obtain
$$
 \frac{\eta_i}{\eta_j}\equiv\frac{A_i}{A_j}\pmod{Q_0},\ \ d(\eta_i,\eta_j)\le\log(6M^3)\le4L_M.
 \eqnum{close}
$$
This contradicts $d(\eta_i,\eta_j)>4L_M$ for $i\ne j$. Hence $\dim W\le2$.

Suppose now that $\dim W=2$. We claim that the projection of $W$ onto any two coordinates is injective. If not, after permuting the coordinates, we may choose two linearly independent vectors $\mathbf m,\mathbf n\in\cA_{\boldsymbol\eta}$ with $m_1n_2=m_2n_1$. Then
$$
 0\ne n_1\mathbf m-m_1\mathbf n=(0,0,v_3,v_4)\in\Lambda_{\boldsymbol\eta},\ \ |v_3|,|v_4|\le2M^2.
$$
Since $\eta_3v_3+\eta_4v_4\equiv0\pmod q$ and $2M^2<q/Q_0$, we have $v_3v_4\ne0$ and $v_p(v_3)=v_p(v_4)$. As in \eqref{close}, we obtain
$$
 \frac{\eta_3}{\eta_4}\equiv-\frac{v_4}{v_3}\pmod{Q_0},\ \ d(\eta_3,\eta_4)\le\log(2M^2)<4L_M,
$$
a contradiction.

When $\dim W=2$, take a basis of $W\cap\Lambda_{\boldsymbol\eta}$ as the rows of a matrix with columns $\mathbf u_i$. By injectivity and Lemma \ref{lat:count}, the projection of this lattice onto coordinates $i,j$ has index $|d_{ij}|>0$ in $\Z^2$, where $d_{ij}=\det(\mathbf u_i,\mathbf u_j)$. We claim that
$$
 I(\boldsymbol\eta)>p^{-4}
 \ \Longrightarrow\ \dim W=2,\ \ \max_{i<j}|d_{ij}|\le p^{1000}.
$$

Partition the range into $O((1+L_M)^4)$ dyadic boxes $\cB$ with $m_i\asymp X_i$, and put $S=\cA_{\boldsymbol\eta}\cap\cB$. If $S$ lies on a line through the origin, then $\#S\ll\min_iX_i$. By \eqref{rs} and $d_2(m)\ll m^{1/100}$, its contribution is
$$
 \ll(\min_iX_i)\prod_i X_i^{-0.49}
 \ll(\max_iX_i)^{-0.49}\ll M^{-0.24}.
$$
If $S$ contains two linearly independent vectors, then $\dim W=2$. By injectivity, every projection of $S$ onto two coordinates also contains two linearly independent vectors. Applying Lemma \ref{lat:count} to the projection onto coordinates $i,j$ and then using Cauchy's inequality and \eqref{rs}, we obtain
$$
 \begin{aligned}
 \#S&\ll X_iX_j/|d_{ij}|,\\
 \sum_{\mathbf m\in S}|b_{m_i}b_{m_j}|^2
 &\ll\frac{(\#S)^{1/2}}{X_iX_j}
 \left(\sum_{a\asymp X_i}d_2(a)^4
       \sum_{b\asymp X_j}d_2(b)^4\right)^{1/2}\\
 &\ll (1+L_M)^{15}|d_{ij}|^{-1/2}.
 \end{aligned}
$$
If $|d_{ij}|>p^{1000}$, let $k,l$ be the remaining indices. Applying Cauchy's inequality to the products $b_{m_i}b_{m_j}$ and $b_{m_k}b_{m_l}$, we find that the contribution of $S$ to $I(\boldsymbol\eta)$ is
$$
 \ll(1+L_M)^{15}|d_{ij}d_{kl}|^{-1/4}
 \ll(1+L_M)^{15}p^{-250}.
$$
If $\dim W=1$ or $|d_{ij}|>p^{1000}$ for some $i,j$, summing over the boxes gives
$$
 I(\boldsymbol\eta)\ll(1+L_M)^4 M^{-0.24}
                   +(1+L_M)^{19}p^{-250}=o(p^{-4}),
$$
as claimed.

Suppose now that $I(\boldsymbol\eta)>p^{-4}$. Fix $\eta_1,\eta_2$ and put $z=\eta_2/\eta_1$. By \eqref{lattice}, $\sum_i\eta_i\mathbf u_i\equiv0\pmod q$. Taking determinants with $\mathbf u_4$ and $\mathbf u_3$, respectively, we obtain
$$
 \begin{aligned}
 d_{34}\,\eta_3/\eta_1&\equiv-d_{14}-d_{24}z\pmod q,\\
 d_{34}\,\eta_4/\eta_1&\equiv d_{13}+d_{23}z\pmod q.
 \end{aligned}
$$
Since $0<|d_{34}|\le p^{1000}$ and $|d_{ij}|\le p^{1000}$, we have $\eta_3/\eta_1,\eta_4/\eta_1\in\mathcal H(z)$, even when $p\mid d_{34}$. For each choice of $\eta_1,\eta_2$ there are therefore at most $|\mathcal H(z)|^2$ choices of $\eta_3,\eta_4$. Lemma \ref{line} with $Q=q$ and $C=1000$ gives the asserted count. Since the projections onto the first two and the last two coordinates are both injective on $W$, Cauchy's inequality and Lemma \ref{lem:detectmass} give
$$
 I(\boldsymbol\eta)\le
 \left(\sum_m|b_mW_M(m)|^2\right)^2\le (1+26c_f)^2p^{2\alpha}.\eqno\hbox{\qedhere}
$$
\end{proof}

We can now estimate the fourth moment of the short sum.

\begin{prop}\label{prop:four}
Uniformly for characters $\chi$ of $\Delta_p$, we have
$$
 \|Y_\chi\|_{4,q}^4+\E_q^*|Z_\chi|^4\ll p^{2+o(1)}L_M^2.
 \eqnum{w}
$$
\end{prop}

\begin{proof}
Since $G(-v)=\overline{G(v)}$ and $B_i=-B_i$, we may replace $\eta$ by $-\eta$ in the two conjugate factors of $|Y_\chi|^4$. By orthogonality over $x\bmod q$, only the quadruples of frequencies satisfying $\sum_i\eta_i m_i\equiv0\pmod q$ contribute. Hence, by \eqref{lattice},
$$
 \left|\|Y_\chi\|_{4,q}^4-\mathcal N\right|\le\frac q{\varphi(q)}
 \sum_{\boldsymbol\eta\in\mathcal T} I(\boldsymbol\eta).
$$
The terms with $I(\boldsymbol\eta)\le p^{-4}$ contribute at most $2|H|^4p^{-4}\le2$. By Lemma \ref{four:separated}, the remaining terms contribute $\ll p^{2+o(1)}L_M^2$. Since $D_*\ll1$ and $\|V\|_{2,q}\ll pL_M$, it follows from \eqref{incl} that
$$
 \|Y_\chi\|_{4,q}^4\ll pL_M\|Y_\chi\|_{4,q}^2+p^{2+o(1)}L_M^2.
$$
Solving this quadratic inequality in $\|Y_\chi\|_{4,q}^2$ and applying \eqref{s6:adjoint}, we obtain
$$
 \E_q^*|Z_\chi|^4\le4^{4R}\E_q^*|Y_\chi|^4
 \le4^{4R}\|Y_\chi\|_{4,q}^4\ll p^{2+o(1)}L_M^2,
$$
which proves the proposition.
\end{proof}

\bigskip
\section{Proofs of the main theorems}\label{sec:diff}

We first prove Theorems \ref{main}, \ref{signed} and \ref{lambda} and then deduce Corollary \ref{cor:sha}. Fix $\beta_E<\beta<1$. In view of Propositions \ref{finite}, \ref{algebra} and \ref{signedtest}, together with the divisibility for the signed Selmer groups recalled below, it suffices to find, for each of the two values of $n$ in \eqref{param}, integers $x,x'$ such that
$$
 p\nmid x,\ \ x\equiv x'\pmod{p^{n-1}},\ \ 0<|S_n(x)-S_n(x')|<p.
$$
We prove this assertion with $S_n$ replaced by $S_{\chi,n}$ for any $\chi\in\widehat{\Delta_p}$.

Recall that $B=\max\{1+\beta,2-\kappa\beta\}$ and $L_M\asymp p^\alpha$, where $0<\alpha<\beta<1$. We shall use the estimates \eqref{u}, \eqref{v} and \eqref{w} of Propositions \ref{second:prop}, \ref{prop:correlation} and \ref{prop:four}, respectively. For each $n$, the same set $\cS$ of primes is used in \eqref{v} and \eqref{w}.

\begin{prop}\label{prob}
Suppose that
$$
 4+2\alpha>3B.
 \eqnum{gap}
$$
Then, uniformly in $\chi$, we have
$$
 \Pr(0<|D_{\chi,n}|<p)\gg p^{2+2\alpha-2B-o(1)}.
 \eqnum{small}
$$
\end{prop}

\begin{proof}
By \eqref{v} and H\"older's inequality with exponents $2,4,4$, we have
$$
 \begin{aligned}
 pL_M&\ll\bigl|\E(D_{\chi,n}\overline{Z_\chi(x)}\,\one_{D_{\chi,n}\ne0})\bigr|\\
   &\le(\E|D_{\chi,n}|^2)^{1/2}
        (\E_q^*|Z_\chi|^4)^{1/4}\Pr(D_{\chi,n}\ne0)^{1/4}.
 \end{aligned}
$$
Raising both sides to the fourth power and using \eqref{u}, \eqref{w} and $L_M\asymp p^\alpha$, we deduce that
$$
 \Pr(D_{\chi,n}\ne0)\gg
 \frac{(pL_M)^4}{p^{2B+2+o(1)}L_M^2}
 \gg p^{2+2\alpha-2B-o(1)}.
 \eqnum{nonz}
$$
On the other hand, a second application of \eqref{u} gives
$$
 \Pr(|D_{\chi,n}|\ge p)\le p^{-2}\E|D_{\chi,n}|^2\ll p^{B-2+o(1)}.
 \eqnum{large}
$$
Since $(2+2\alpha-2B)-(B-2)=4+2\alpha-3B>0$ by \eqref{gap}, it follows from \eqref{nonz} and \eqref{large} that
$$
 \Pr(0<|D_{\chi,n}|<p)
 =\Pr(D_{\chi,n}\ne0)-\Pr(|D_{\chi,n}|\ge p)
 \gg p^{2+2\alpha-2B-o(1)}.\eqno\hbox{\qedhere}
$$
\end{proof}

\begin{prop}\label{smallpair}
Fix $\beta_E<\beta<1$. Let $p\nmid N$ be a sufficiently large prime and let $\chi$ be any character of $\Delta_p$. For each of the two values of $n$ in \eqref{param}, there exist integers $x,x'$ prime to $p$ such that
$$
 x\equiv x'\pmod{p^{n-1}},\ \ 0<|S_{\chi,n}(x)-S_{\chi,n}(x')|<p.
$$
\end{prop}

\begin{proof}
To apply Proposition \ref{prob}, we need $0<\alpha<\beta$ satisfying \eqref{gap}. By the definitions of $B$ and $\kappa$, we have
$$
 \begin{aligned}
 \max\{0,(3B-4)/2\}<\beta
 &\ \Longleftrightarrow\ 4+2\beta>\max\{3+3\beta,6-3\kappa\beta\}\\
 &\ \Longleftrightarrow\ \beta_E=\frac{2}{2+3\kappa}<\beta<1.
 \end{aligned}
$$
Choose $\max\{0,(3B-4)/2\}<\alpha<\beta$. Then \eqref{small} gives $\Pr(0<|D_{\chi,n}|<p)>0$ for both values of $n$, as required.
\end{proof}

We now apply Proposition \ref{smallpair} to the trivial character. For all sufficiently large primes $p$ of good reduction for $E$, we shall prove that
$$
 \mu_E=0
$$
if $p$ is ordinary, and that
$$
 \mu_E^+=\mu_E^-=\mu_E^{\an,+}=\mu_E^{\an,-}=0
$$
if $p$ is supersingular.

\begin{proof}[Proof of Theorems \ref{main} and \ref{signed}]
For the vanishing of $\mu$, it suffices to take $(\alpha,\beta)=(3/4,4/5)$. Then $B=9/5$ for every $E$, and we obtain from \eqref{nonz} and \eqref{large} that
$$
 \Pr(D_n\ne0)\gg p^{-1/10-o(1)},\ \ \Pr(|D_n|\ge p)\ll p^{-1/5+o(1)}.
$$
Hence $\Pr(0<|D_n|<p)>0$ for all sufficiently large $p$.

More generally, fix $\beta_E<\beta<1$ and put $n_0=\lfloor p^\beta/\log p\rfloor$. For all sufficiently large $p$ and each $n\in\{n_0,n_0-1\}$, Proposition \ref{smallpair} with $\chi=\triv$ gives $x,x'$ with $0<|D_n|<p$. Since $D_n\in\Z$ by \eqref{symbols} and \eqref{s2:sum}, we have
$$
 p\nmid x,\ \ x\equiv x'\pmod{p^{n-1}},\ \ S_n(x)\not\equiv S_n(x')\pmod p.
 \eqnum{s3:pair}
$$

Suppose first that $p$ is ordinary. Applying Proposition \ref{finite} to \eqref{s3:pair} with $\chi=\triv$ and $n=n_0$, we obtain from \eqref{periods} and \eqref{div} that
$$
 \mu_E=\mu_E^{\an}=0,\ \ \lambda_E=\lambda_E^{\an}<(p-1)p^{n_0-2}.
 \eqnum{s3:ordinary}
$$

Suppose next that $p$ is supersingular. We use both levels in \eqref{s3:pair}, one for each sign. For $s\in\{+,-\}$, it follows from Kobayashi \cite[Theorems 4.1 and 7.3(ii)]{Kob} and Pollack--Rubin \cite[Theorem 7.3]{PR} (see \cite[Theorems 3.4 and 3.6]{KK}) that $X_E^{-s}(\Q_\infty)$ is a finitely generated torsion module over $\Lambda$ and
$$
 (L_p^s)\subseteq\Char_\Lambda X_E^{-s}(\Q_\infty).
$$
In the CM case, equality holds. Indeed, the isogeny $\phi_0$ in the proof of Proposition \ref{algebra} commutes with the local trace maps and hence identifies the signed Selmer groups for $p\nmid\deg\phi_0$. In the non-CM case, as in the proof of Proposition \ref{algebra}, the Galois representation on $E[p]$ is surjective for all sufficiently large $p$. Let $f_E^{-s}$ generate $\Char_\Lambda X_E^{-s}(\Q_\infty)$. Writing $L_p^s=f_E^{-s}h_s$ with $h_s\in\Lambda$, we have
$$
 \mu_E^{-s}+\mu(h_s)=\mu_E^{\an,s},\ \ \lambda_E^{-s}+\lambda(h_s)=\lambda_E^{\an,s}.
$$
Since $2d_{\rm KK}\in\Z_p^\times$ for all sufficiently large $p$, we may apply Proposition \ref{signedtest} to \eqref{s3:pair} with $n=m+1$. Thus, for $m=n_0-1,n_0-2$, we obtain
$$
 \mu_E^{-s_m}=\mu_E^{\an,s_m}=0,\ \ \lambda_E^{-s_m}\le\lambda_E^{\an,s_m}<(p-1)p^{m-1}-q_m.
 \eqnum{s3:supersingular}
$$
Since $\{s_{n_0-1},s_{n_0-2}\}=\{+,-\}$, this completes the proof of both theorems.
\end{proof}

We now show that the bounds in \eqref{s3:ordinary} and \eqref{s3:supersingular} are both less than $\exp(p^\beta)$ for any fixed $\beta>\beta_E$ and all sufficiently large $p$.

\begin{proof}[Proof of Theorem \ref{lambda}]
Let $\beta_E<\beta<1$. For $m=n_0-1,n_0-2$, we have
$$
 (p-1)p^{m-1}-q_m\le(p-1)p^{n_0-2}<p^{n_0}=\exp(n_0\log p)\le\exp(p^\beta).
$$
The two assertions now follow from \eqref{s3:ordinary} and \eqref{s3:supersingular}, respectively. For $\beta\ge1$, the result follows from the case $\beta=4/5$.
\end{proof}

We now prove Corollary \ref{cor:sha}.
\begin{proof}[Proof of Corollary \ref{cor:sha}]
Write $\mathfrak S_n=\Sel_E(\Q_n)_p$ for $n\in\Z_{\ge0}\cup\{\infty\}$. For all sufficiently large ordinary primes $p$, we have $E(\Q)[p]=0$. By Greenberg \cite[Propositions 3.9 and 4.14]{Gre}, restriction identifies $\mathfrak S_n$ with a subgroup of $\mathfrak S_\infty$, and $X_E(\Q_\infty)$ has no nonzero finite $\Lambda$-submodule. By Theorem \ref{main} and the structure theorem, we have
$$
 X_E(\Q_\infty)\simeq\Z_p^{\lambda_E},\ \ \bigcup_{n\ge0}\mathfrak S_n[p^k]=\mathfrak S_\infty[p^k]\simeq (\Z/p^k\Z)^{\lambda_E}
$$
as $\Z_p$-modules. For fixed $k$, the increasing sequence $\mathfrak S_n[p^k]$ therefore stabilises. The Kummer exact sequence
$$
 0\longrightarrow E(\Q_n)\otimes(\Q_p/\Z_p)\longrightarrow\mathfrak S_n
 \longrightarrow\Sha_E(\Q_n)[p^\infty]\longrightarrow0
$$
splits as a sequence of abelian groups since the first term is divisible. Thus we obtain
$$
 (\Z/p^k\Z)^{r_n}\oplus\Sha_E(\Q_n)[p^k]\simeq\mathfrak S_n[p^k]\subseteq\mathfrak S_\infty[p^k],
$$
with equality on the right for all sufficiently large $n$. Taking $k=1$ and applying Theorem \ref{lambda} gives the first assertion. Since $r_n\le r_{n+1}\le\lambda_E$, we have $r_n=r_\infty$ for all sufficiently large $n$. The second assertion follows by cancellation.
\end{proof}

\bigskip
\section{Iwasawa invariants of the other branches}\label{sec:characters}

We return to ordinary primes. Via $\Delta_p\simeq(\Z/p\Z)^\times$, we regard each $\chi\in\widehat{\Delta_p}$ as a Dirichlet character modulo $p$. We use the Fricke involution to relate the sums attached to $\chi$ and $\chi^{-1}$. For all sufficiently large ordinary primes $p$, we deduce that $\mu(\mathcal L_\chi)=0$ for every character $\chi$ of order $1,2,3,4$ or $6$. We then give a lower bound for the number of characters for which both $\mu$ and $\lambda$ vanish.

\begin{prop}\label{loworder}
Fix $\beta>\beta_E$. For all sufficiently large ordinary primes $p$ and all characters $\chi$ of $\Delta_p$ of order $1,2,3,4$ or $6$, we have
$$
 \mu(\mathcal L_\chi)=0,\ \ \lambda(\mathcal L_\chi)<\exp(p^\beta).
$$
\end{prop}

\begin{proof}
We may suppose that $\beta<1$. Put $n=\lfloor p^\beta/\log p\rfloor$, $q=p^n$ and $H=H_q$. With the notation of \eqref{diffdef}, suppose that
$$
 \iota_p(D_{\chi,n})\equiv0\pmod p
 \ \ \text{whenever}\ \ x\equiv x'\pmod{q/p},\ \ p\nmid x.
 \eqnum{allpairs}
$$
For $p\nmid x$, put $x^\#\equiv-(Nx)^{-1}\pmod q$. Since $(\eta x)^\#=\eta^{-1}x^\#$ for $\eta\in H$, it follows from \eqref{s2:sum} and the Fricke relation \eqref{fricke} that
$$
 S_{\chi^{-1}}(x^\#)=\sum_{\eta\in H}\chi(\eta)s^{\epsilon_\chi}\left(\frac{(\eta x)^\#}{q}\right)=-\epsilon_NS_\chi(x).
$$
Since $x\mapsto x^\#$ is an involution preserving congruences modulo $q/p$, \eqref{allpairs} holds also for $\chi^{-1}$.

Proposition \ref{smallpair} gives
$$
 x\equiv x'\pmod{q/p},\ \ 0<|D_{\chi,n}|<p
$$
for some units $x,x'$ modulo $q$. For this pair, \eqref{allpairs} gives $\iota_p(D_{\chi,n}),\iota_p(D_{\chi^{-1},n})\in p\Z_p$. On the other hand, if $r=\ord(\chi)\in\{1,2,3,4,6\}$, then
$$
 D_{\chi,n}\in\Z[\zeta_r],\ \ D_{\chi^{-1},n}=\overline{D_{\chi,n}},\ \ D_{\chi,n} D_{\chi^{-1},n}=|D_{\chi,n}|^2\in\Z,
$$
since $[\Q(\zeta_r):\Q]\le2$. It follows that
$$
 p^2\mid D_{\chi,n} D_{\chi^{-1},n},\ \ 0<D_{\chi,n} D_{\chi^{-1},n}<p^2,
$$
a contradiction. It follows from Proposition \ref{finite} that $\mu(\mathcal L_\chi)=0$ and $\lambda(\mathcal L_\chi)<(p-1)p^{n-2}<\exp(p^\beta)$.
\end{proof}

\begin{thm}\label{many}
There is a constant $C_E>0$ such that, for all sufficiently large ordinary primes $p$, we have
$$
 \#\{\chi\in\widehat{\Delta_p}:
       \mu(\mathcal L_\chi)=\lambda(\mathcal L_\chi)=0\}
 \ge \frac{p-1}{2}-C_E\,\frac{p\log\log p}{\log p}.
$$
\end{thm}

\begin{proof}
For $\chi\ne\triv$, the sum $A(\chi)$ in Lemma \ref{interpolation} equals $S_{\chi,1}(1)$. By that lemma and \eqref{s2:coeff}--\eqref{series}, we obtain on putting $T=0$ that
$$
 A(\chi)=c_{\epsilon_\chi}\tau(\chi)L(E,\chi^{-1},1),\ \ \mathcal L_\chi(0)=\alpha_p^{-1}\iota_p(A(\chi)).
$$
Let $\mathcal G=\{\chi\ne\triv:A(\chi)\ne0\}$ and $g=\#\mathcal G$. By the factorisation
$$
 L(E/\Q(\zeta_p),s)=L(E,s)
 \prod_{\chi\in\widehat{\Delta_p},\ \chi\ne\triv}L(E,\chi,s)
$$
and the main theorem of Dasgupta--Khan \cite{DK}, we obtain
$$
 0\le p-2-g\le\ord_{s=1}L(E/\Q(\zeta_p),s)
 \ll_{E,\eps}p^{45/52+\eps}.
$$
Thus, $g=p-1+O_E(p^{9/10})$. For $\sigma\in\Gal(\Q(\zeta_{p-1})/\Q)$, put $\chi^\sigma=\sigma\circ\chi$. Since $A(\chi)^\sigma=A(\chi^\sigma)$ and $\iota_p(A(\chi))\in\Z_p$, we have
$$
 \mathcal A=\prod_{\chi\in\mathcal G}A(\chi)\in\Z\setminus\{0\},\ \ p^k\mid\mathcal A,\ \ k=\#\{\chi\in\mathcal G:\iota_p(A(\chi))\in p\Z_p\}.
$$

We apply \eqref{split} with $q=p$ and $y=1/(\sqrt N p)$. Using $t|f(x+it)|\ll_E1$ for $t>0$ and $|f(x+it)|\ll_E e^{-2\pi t}$ for $t\ge1$, we obtain
$$
 |s^\pm(a/p)|\ll_E
 \int_y^1\frac{\dd t}{t}+\int_1^\infty e^{-2\pi t}\dd t
 \ll_E\log p\ \ (p\nmid a).
$$
Applying the orthogonality of characters separately to $s^+$ and $s^-$, we obtain
$$
 \sum_{\chi\in\mathcal G}|A(\chi)|^2
 \le(p-1)\sum_{a=1}^{p-1}
       \bigl(|s^+(a/p)|^2+|s^-(a/p)|^2\bigr)
 \ll_E p^2(\log p)^2.
$$
Comparing the geometric and arithmetic means of $|A(\chi)|^2$ for $\chi\in\mathcal G$, we obtain
$$
 p^k\le|\mathcal A|\le
 \left(\frac1g\sum_{\chi\in\mathcal G}|A(\chi)|^2\right)^{g/2}
 \le\bigl(Cp(\log p)^2\bigr)^{g/2}
$$
for some $C=C(E)>0$. Taking logarithms, we find that
$$
 \#\{\chi:\mathcal L_\chi(0)\in\Z_p^\times\}
 \ge g-k\ge\frac{p-1}{2}-O_E\left(\frac{p\log\log p}{\log p}\right).
$$
Since $\mathcal L_\chi(0)\in\Z_p^\times$ if and only if $\mu(\mathcal L_\chi)=\lambda(\mathcal L_\chi)=0$, the result follows.
\end{proof}

\medskip
\noindent\textbf{Acknowledgements.} AI tools were used for proofreading and language editing.

\bigskip

\noindent Haoyuan Geng, {\it Research Center for Mathematics and Interdisciplinary Sciences, Shandong University, Qingdao, Shandong, China.}

\smallskip
\noindent {\it E-mail:} knk2004@mail.sdu.edu.cn

\bigskip

\noindent Shuai Zhai, {\it Mathematical Research Center, Shandong University, Jinan, Shandong, China.}

\smallskip
\noindent {\it E-mail:} zhai@sdu.edu.cn

\end{document}